\documentclass[a4paper,reqno,11pt]{amsart}
\usepackage{amssymb,amsmath,amsthm}
\usepackage{graphicx}
\usepackage{mathrsfs}
\usepackage{hyperref}
\usepackage{tikz}
\usetikzlibrary{arrows.meta,calc,decorations.pathreplacing}
\IfFileExists{srcltx.sty}{\usepackage[active]{srcltx}}{}
\usepackage{graphicx}
\usepackage{mathrsfs}
\usepackage{geometry}
\usepackage{color}

\colorlet{BLUE}{blue}

\usepackage{epsfig,amsmath}
\usepackage[english]{babel}
\usepackage{amsmath,amsfonts,amssymb,amscd,color,epsfig,amsthm}
\providecommand{\th}{Theorem}

\newcommand{\Imp}{\operatorname{Imp}}

\newcommand{\Int}{\operatorname{int}}

\newtheorem{newthm}{Theorem}
\newtheorem*{mainlemma}{Main Lemma}
\newtheorem{theorem}{Theorem}[section]
\newtheorem{lemma}[theorem]{Lemma}
\newtheorem{proposition}[theorem]{Proposition}
\newtheorem{corollary}[theorem]{Corollary}

\theoremstyle{remark}

\theoremstyle{plain}

\theoremstyle{remark}
\newtheorem{remark}[theorem]{Remark}
\theoremstyle{plain}

\numberwithin{equation}{section}

\newcommand{\wt}{\widetilde}
\newcommand{\wh}{\widehat}

\def\v{\mathbf v}

\def\g{\gamma}
\def\G{\Gamma}

\def\x{\xi}

\def\C{\mbox{$\mathbb C$}}
\def\T{\mbox{$\mathbb T$}}

\def\D{\mathbb D}

\def\lv{ \left(\begin{matrix} }
 \def\rv{\end{matrix}\right)}

\def\a{\alpha}

\usepackage{tikz}
\usetikzlibrary{arrows}
\tikzstyle{every picture}=[> = to]
\tikzset{cdlabel/.style={execute at begin node=$\scriptstyle,execute at end node=$}}
\tikzset{implication/.style={double equal sign distance, -implies}}
\tikzset{biimplication/.style={double equal sign distance, implies-implies}}

\newcommand{\PaperNeedspace}[1]{\par\begingroup
  \dimen0=#1\relax\advance\dimen0 by\pagetotal
  \ifdim\dimen0>\pagegoal\newpage\fi\endgroup}
\newcommand{\Disk}{\mathbb D}

\newcommand{\Real}{\mathbb R}

\newcommand{\dist}{\operatorname{dist}}

\newcommand{\one}{\mathbf 1}
\newcommand{\id}{\operatorname{id}}

\newcommand{\dm}{\,\mathrm d}

\newcommand{\tor}{\mathbb T}
\newcommand{\ints}{\mathbb Z}
\newcommand{\pl}{\mathbb C}
\newcommand{\uphalf}{\mathbb H}
\newcommand{\sph}{\overline{\mathbb C}}
\newcommand{\partn}{\mathcal D}
\newcommand{\dH}{d_{\mathrm H}}
\newcommand{\area}{\operatorname{area}}
\newcommand{\diam}{\operatorname{diam}}

\newcommand{\asymle}{\lesssim}
\newcommand{\arxivref}[1]{\href{https://arxiv.org/abs/#1}{\texttt{arXiv:#1}}}

\definecolor{rayink}{RGB}{20,79,113}
\definecolor{raywarm}{RGB}{151,66,22}
\definecolor{raylight}{RGB}{234,242,246}
\tikzset{fine/.style={line width=.55pt},darkline/.style={rayink,line width=1.15pt},
  warmline/.style={raywarm,line width=1.15pt},
  raytip/.style={-{Stealth[length=1.8mm,width=1.35mm]}},
  raypic/.style={font=\small,line cap=round,line join=round}}

\hypersetup{colorlinks=true,allcolors=black,
  pdfauthor={Yan Gao, Peng Huang, Wenjuan Peng},pdftitle={External Rays at Quadratic Cremer Points},
  pdfsubject={External rays and branching at quadratic Cremer fixed points},
  pdfkeywords={Cremer point, external ray, Siegel disk, quasiconformal reflection, biaccessibility}}
\title[External rays at quadratic Cremer points]{External Rays at Quadratic Cremer Points}

\author{Yan Gao}

\author{Peng Huang}

\author{Wenjuan Peng}

\subjclass[2020]{Primary 37F10; Secondary 37F20, 37F50, 37F31.}
\date{}
\allowdisplaybreaks[1]

\begin{document}

\begin{abstract}
 We prove that \(2^{\aleph_0}\) external rays land at every quadratic Cremer fixed point, and removing this fixed point from the Julia set leaves \(2^{\aleph_0}\) connected components of uniformly positive diameter. The key ingredient is an a priori bound on the mean diameter of marked internal rays in a Siegel disk.
\end{abstract}
\maketitle

\section{Introduction}\label{sec:intro}

For each irrational \(\alpha\in(0,1)\), we consider the quadratic polynomial
\[
  P_\alpha(z)=e^{2\pi i\alpha}z+z^2.
\]
Its unique critical point \(c=-e^{2\pi i\alpha}/2\) has modulus \(1/2\).
We denote the Julia set of \(P_\alpha\) by \(J(P_\alpha)\). If \(P_\alpha\) is not
linearizable near \(0\), we call \(0\) a \emph{Cremer point} and
\(P_\alpha\) a \emph{Cremer polynomial}.

In 1992, Milnor \cite[Problems~4 and~6]{M1} raised two questions
concerning quadratic Cremer polynomials. He asked whether any external
ray can land at the Cremer point, and how many connected components
remain after removing this point from the Julia set. In particular,
he asked whether the number of such components is countably infinite.

Our first theorem settles both questions.

\begin{newthm}\label{thm:A}
If \(P_\alpha\) is Cremer, then exactly \(2^{\aleph_0}\) external rays
land at \(0\). Moreover, for every \(0<r<1/2\), exactly \(2^{\aleph_0}\)
connected components of \(J(P_\alpha)\setminus\{0\}\) have diameter
greater than \(r\).
\end{newthm}

Theorem~\ref{thm:A} also gives an affirmative answer to a question of
McMullen (see \cite{SZ} and \cite[\S\,1]{BO}). He asked whether the
Julia set of a quadratic Cremer polynomial can contain a
\emph{biaccessible point}, that is, a point at which at least two
distinct external rays land. By combining Theorem~\ref{thm:A} with a result of Schleicher
and Zakeri \cite[Theorem~3]{SZ}, we obtain the following
complete characterization.

\begin{corollary}\label{cor:bi}
If $P_\alpha$ is Cremer, 
its set of biaccessible points is
$\bigcup_{n\geq0}P_{\alpha}^{-n}(0)$. 
\end{corollary}

Theorem~\ref{thm:A} determines the cardinality of the set of
external rays landing at $0$. To describe these rays more
precisely, we associate to each phase of the rotation by
$\alpha$ an external angle.

We identify $\tor=\Real/\ints$ with $\partial\Disk$ by
$x\mapsto e^{2\pi i x}$ and write $m_{\tor}$ for the normalized length.
We use $x$ for a point of the \emph{phase circle}, on which the
dynamics is the rotation $x\mapsto x+\alpha$, and $\theta$ for a
point of the \emph{external circle}, on which the dynamics is the
doubling map $\tau(\theta)=2\theta\bmod 1$.  The following code relates
the two circles.

We partition the phase circle into
$[0,1-\alpha)$ and $[1-\alpha,1)$, labeled $0$ and $1$,
respectively. For $x\in\tor$, let $(\epsilon_n(x))_{n\geq1}$
be its itinerary under the rotation $x\mapsto x+\alpha$
with respect to this partition. Thus
$
  \epsilon_n(x)=\one_{[1-\alpha,1)}(x+(n-1)\alpha).
$
We read this itinerary as a binary expansion to define the external angle
\[
  \Theta_\alpha(x)=\sum_{n\geq1}2^{-n}\epsilon_n(x).
\]
Since rotation shifts the itinerary one place to the left,
we have
\[
  \tau^n(\Theta_\alpha(x))=\Theta_\alpha(x+n\alpha)
  \qquad(n\geq0).
\]

For Cremer $P_\alpha$, the impression at angle
$\Theta_\alpha(x)$ contains $0$ for every $x\in\tor$
\cite[\S\,3]{BO}.
We show that for almost every $x$ this impression
consists of $0$ alone.

\begin{newthm}\label{thm:B}
If $P_\alpha$ is Cremer, the set
$$
  {Y_\alpha}=\big\{x\in\tor:\Imp_{P_\alpha}(\Theta_\alpha(x))=\{0\}\big\}
$$
has full Lebesgue measure in $\tor$, while its complement
has cardinality $2^{\aleph_0}$.
\end{newthm}

Here $\Imp_{P_\alpha}$ denotes the full prime end impression
(see Section~\ref{sec:rays}), and a singleton impression forces ray landing.
{Blokh, Buff, Ch\'eritat and Oversteegen
\cite[\S\,1]{BBCO} asked whether a quadratic Cremer polynomial can have only nondegenerate
impressions. Theorem~\ref{thm:B} rules this out.}

\begin{remark}
Both assertions of Theorem~\ref{thm:B} concern the phase circle.
On the external circle, the set of angles whose rays land at $0$ has
logarithmic capacity zero by Beurling's theorem \cite[Theorem~9.19]{Pom}
and hence Hausdorff dimension zero by Frostman's lemma
\cite[Theorem~8.8]{Mat}.
\end{remark}

\subsection{A priori bounds for Siegel disks}\label{sec:apriori}
To prove Theorems~\ref{thm:A} and~\ref{thm:B}, we approximate quadratic
Cremer polynomials by Siegel polynomials of bounded type.
A key ingredient in our argument is an a priori bound on the
\emph{mean diameter} of marked internal rays in the approximating
Siegel disks.

Let $\omega\in(0,1)$ be an irrational number of
\emph{bounded type}, i.e., its continued fraction
coefficients are bounded. We denote its convergents by $p_m/q_m$
and the Siegel disk of $P_\omega$ at $0$ by $Z$.
Let $I_j\subset\overline Z$ be the internal ray
from $0$ to the $j$-th backward iterate of the critical point
on $\partial Z$.  For $k\geq0$, set
\begin{equation}\label{eq:escape}
 \rho_k(\omega)=\sup\{r>0:P_\omega^k(D(0,r))\subset D(0,4)\},
\end{equation}
where $D(0,r):=\{z:|z|<r\}$.
This is the maximal radius such that orbits stay in \(D(0,4)\) for the first \(k\) steps, since $|P_\omega(z)|\geq |z|(|z|-1)$.

\newcommand{\MainLemmaStatement}{There exist absolute constants $C,\kappa,\delta>0$ and an integer
$m_*\geq1$ such that for every bounded-type irrational
$\omega\in(0,1)$ and every $m\geq m_*$, with $Q=q_{m+1}(\omega)$,
we have
\[
 \frac{1}{Q}\sum_{j=0}^{Q-1}\diam I_j
        \leq C\,\rho_{\lfloor\kappa m\rfloor}(\omega)^\delta.
\]}
\phantomsection\label{lem:main}
\begin{mainlemma}
\MainLemmaStatement
\end{mainlemma}

For each fixed $\omega$ of bounded type, the landing points
of the $I_j$ are dense in $\partial Z$. Since the critical
point has modulus $1/2$, we have
\[
    \limsup_{j\to\infty}\diam I_j\geq 1/2.
\]
Nevertheless, the \hyperref[lem:main]{Main Lemma} implies
that the mean diameter tends to zero as $\omega$ approaches
a Cremer rotation number and $m\to\infty$.

\smallskip
\noindent{\bf Uniform quasiconformal reflections.}
The challenge in proving the \hyperref[lem:main]{Main Lemma} is to
control all the marked internal rays simultaneously as the geometry
of the Siegel disk degenerates. Our approach rests on a second
a priori bound for Siegel disks, which is of independent interest.

Dudko and Lyubich \cite[Theorem~1.3]{DL} showed that
$\overline Z$ is contained in a closed $K$-quasidisk
on which $P_\omega$ is injective, with $K$ absolute.
We use the real bounds of Dudko and Lim \cite[Theorem~3.2]{DLi}
to establish an a priori bound for the reflections of $Z$ itself.

In linearizing coordinates, each $I_j$ is a radius.
Reflection across the diameter containing this radius
induces an anticonformal involution $\mathcal R_j$ of $Z$.
We prove that all $q_{m+1}$ reflections
$\mathcal R_j$, $0\leq j<q_{m+1}$, extend to
$K$-quasiconformal involutions of a \emph{common} Jordan
domain $W=W_m(\omega)\supset\overline Z$, with an
absolute constant $K$.
Moreover, a single parametrization of $\partial W$
conjugates their boundary actions to the corresponding
reflections of the unit circle
(Theorem~\ref{thm:reflection}).

In the Riemann disk of $W$, an arc containing many marked
directions has reflected images that cover the circle many
times. Uniform quasiconformality bounds the lengths of these
images. This gives the counting estimate needed in the area
argument for the Main Lemma.

\subsection{Outline of the proof}
The idea is to join $0$ to both ends of an equipotential arc.
If the equipotential arc and both connections lie near $0$, they trap the
tails of all external rays crossing the interior of the equipotential arc.

\smallskip
$\bullet$ \emph{Internal connections.}
We approximate $P=P_\alpha$ by Siegel polynomials of bounded type.
Along a common subsequence, the closed Siegel disks
converge in the Hausdorff metric to a continuum $H\subset J(P)$
on which $P$ acts as a homeomorphism, and for each fixed $k$,
the $k$th marked internal rays converge to a continuum $E_k\subset H$
joining $0$ to $c_k=(P|_H)^{-k}(c)$.
By the \hyperref[lem:main]{Main Lemma}, the mean diameter of
these connections over $0\leq k<q_{m+1}(\alpha)$ tends to
zero as $m\to\infty$.

\smallskip
$\bullet$ \emph{External connections.}
We join $c$ to the landing point of $R_P(0)$ by a continuum
in $J(P)$ and extend it along the ray to potential $1$.
The pullback through $c_k$ is the marked chain $L_k^+$.
Together with $E_k$ it gives the connection
\[
  0 \ \xrightarrow{\ E_k\ }\ c_k
    \ \xrightarrow{\ L_k^+\ }\ R_P(\theta_k,2^{-k}).
\]
By the bubble estimate of Dudko and Lim~\cite{DLi} and the Shrinking
Lemma, the marked chains with $q_m\leq k<q_{m+1}$ are also short
on average.

\smallskip
$\bullet$ \emph{Trapping the rays.}
The external angles $\theta_k$ inherit the circular order
of the phases $x_k=-k\alpha$. We pair chains with neighboring
phases and extend one along its ray until both end on the
same equipotential.

By the diameter and area estimates (Lemma \ref{lem:cost}), most pairs, together
with the intervening equipotential arc, trap the tails of
a whole interval of rays arbitrarily close to $0$.
Along a subsequence with $q_m/q_{m+1}\to0$, the corresponding
phase arcs cover a proportion of the circle tending to one.
Then
$\Imp_P(\Theta_\alpha(x))=\{0\}$ for almost every $x$.
The injectivity of $\Theta_\alpha$ yields
$2^{\aleph_0}$ distinct rays landing at $0$.

\smallskip
$\bullet$ \emph{Branching and exceptional phases.}
We use pairs of rays landing at $0$ to separate nonzero
limits of the critical orbit with distinct limiting phases.
Recurrence of $c$ yields a perfect set of phases
whose corresponding limits stay uniformly away from $0$.
Since each component accumulates at $0$, their diameters
are bounded away from zero.
All but countably many of these phases are exceptional.
 \begin{remark}
 The only arithmetic property of the Cremer rotation
 number used in the proof is the unboundedness of its continued
 fraction coefficients. This allows us to choose a sequence of
 levels $m\to\infty$ with $q_m/q_{m+1}\to0$.
 \end{remark}

\smallskip
\PaperNeedspace{9\baselineskip}
\noindent\textbf{Organization of the paper.}
In Section~\ref{sec:rays}, we establish estimates for external ray
segments and equipotential arcs. In Section~\ref{sec:rotation}, we
recall the theory of pseudo-Siegel disks and derive the estimates for
rotation partitions needed in Section~\ref{sec:geometry}.
In Section~\ref{sec:geometry}, we construct the uniform quasiconformal
reflections and prove Theorem~\ref{thm:reflection}. We then prove
the \hyperref[lem:main]{Main Lemma} in Section~\ref{sec:mean}.
In Section~\ref{sec:outside}, we return to the Cremer polynomial and
establish the mean diameter estimates and the circular order
correspondence. In Section~\ref{sec:landing}, we prove
Theorems~\ref{thm:A} and~\ref{thm:B} and Corollary~\ref{cor:bi}.
Appendices~\ref{sec:conformal} and~\ref{sec:squaregluing} contain
auxiliary results on conformal and quasisymmetric maps.

\subsection{Conventions}

\vspace{3pt}

$\bullet$ Siegel disks and bubbles are open, while pseudo-Siegel
disks are closed.  \vspace{2pt}

$\bullet$ On the circle $\tor$, we measure arcs in turns and use the shorter
arc distance $\|x-y\|_{\tor}$. In the plane we use Euclidean distances $|z-w|$, lengths
and areas. \vspace{2pt}

$\bullet$
We write $A\lesssim B$ if $A\leq CB$ for some absolute
constant $C>0$, and $A\asymp B$ if both $A\lesssim B$
and $B\lesssim A$. Unless  specified, all implicit
constants are absolute. \vspace{2pt}

$\bullet$ Two arcs \emph{overlap} if their intersection contains an open arc.

\vspace{10pt}

\PaperNeedspace{10\baselineskip}
\noindent{\bf Acknowledgments.} The first author is supported by the NSFC
Grant No.~12671097. The third author is supported by the NSFC
Grant Nos.~12671099, 12271115 and 12288201.

\medskip
\noindent{\bf Use of artificial intelligence.} The authors used ChatGPT (OpenAI) to explore mathematical ideas, develop and examine proof strategies, and assist with the preparation of the manuscript and figures. Some of the key ideas underlying Theorem 4.1 and the tile estimates in Section 4.1 arose from these discussions. The authors take full responsibility for the mathematical content of this paper.

\section{Diameter bounds for external-ray and equipotential arcs}\label{sec:rays}

Let $f$ be a monic polynomial of degree $d\geq2$ with connected Julia set.
We denote by $U_f(\infty)$ the basin of infinity of $f$ and by
\[\chi_f: U_f(\infty)\to \C\setminus \overline{\D}\]
the B\"ottcher coordinate, normalized by $\chi_f(z)/z\to 1$ as $z\to\infty$.
The Green function of $f$ is given by $G_f(z)=\log|\chi_f(z)|$
on $U_f(\infty)$ and $G_f(z)=0$ elsewhere.
For every $t>0$ and $\theta\in[0,1)$, we define
\[R_f(\theta,t):=\chi_f^{-1}(e^{t+2\pi i\theta}).\]
{The \emph{external ray} of angle $\theta$ is
$R_f(\theta)=\{R_f(\theta,t):t>0\}$. For $t>0$, let}
\[
 {\Omega_f(t)=\{z\in\C:G_f(z)<t\}.}
\]
{Its boundary $\partial\Omega_f(t)$ is the
\emph{equipotential curve} of potential $t$.}

We say that $R_f(\theta)$ \emph{lands} at $z\in J(f)$ if
$
 \lim_{t\to0^+}R_f(\theta,t)=z.
$
The \emph{impression} $\Imp_f(\theta)$ of the angle $\theta$
is the set of all limits of $R_f(\theta_n,t_n)$ with
$t_n\to0^+$ and $\theta_n\to\theta$ in $\T$.
A diagonal argument shows that the graph of
$\theta\mapsto\Imp_f(\theta)$ is closed. In other words,
\[
 \theta_j\to\theta,\quad z_j\to z,\quad z_j\in{\Imp_f}(\theta_j)
                 \quad\Longrightarrow\quad z\in{\Imp_f}(\theta).
\]
In particular, a singleton impression implies landing.

We estimate the lengths of external ray segments and the diameters
of equipotential arcs. We use these estimates in
Propositions~\ref{prop:total} and~\ref{prop:trap}, respectively.

\begin{lemma}\label{lem:cost}
Let $f$ be as above.
Fix $0<t\leq1$ and denote $\mathscr A(t)=\area\{z:0<G_f(z)<2t\}$.
For a finite family of ray segments, set
\[
 s_j=\operatorname{length}R_{f}(\xi_j,(a_j,b_j]),
 \quad \xi_j\in\tor\text{ and }0<a_j<b_j\leq t .
\]
The index $j$ is \emph{active} at potential $u$ if $a_j<u\leq b_j$.  Suppose
$\|\xi_j-\xi_i\|_{\tor}\geq u/2$ whenever $j\ne i$ are both
active at $u$.  Then, with an absolute constant $C$,
\begin{equation}\label{eq:cost}
        \sum_j\frac{s_j^2}{\log(b_j/a_j)}\leq C\mathscr A(t).
\end{equation}
Moreover, the diameters of the $t$-equipotential arcs satisfy
\begin{equation}\label{eq:equip}
      \sup_{|I|\leq t}\diam\{R_f(\theta,t):\theta\in I\}
                     \leq C\sqrt{\mathscr A(t)} .
\end{equation}
\end{lemma}
\begin{proof}
Let \(\psi_f(w)=\chi_f^{-1}(e^w)\). Then \(\psi_f\) is univalent on the cylinder \(\{\Re w>0\}/(2\pi i\ints)\), and
\(G_f(\psi_f(w))=\Re w\).
We set \(w_j(u)=u+2\pi i\xi_j\), so that
\(R_f(\xi_j,u)=\psi_f(w_j(u))\). By Cauchy--Schwarz with respect
to the measure \(\dm u/u\),
\[
 s_j^2=\left(\int_{a_j}^{b_j}u|\psi_f'(w_j(u))|\frac{\dm u}{u}\right)^2
 \leq\log(b_j/a_j)\int_{a_j}^{b_j}u^2|\psi_f'(w_j(u))|^2\frac{\dm u}{u}.
\]

For \(0<u\leq t\), we consider the strip
\[
 V_u=\{w:3u/4<\Re w<5u/4\}.
\]
For distinct active indices \(i,j\), the distance between \(w_i(u)\) and
\(w_j(u)\) on the cylinder is \(2\pi\|\xi_j-\xi_i\|_{\tor}\geq\pi u\).
Thus the disks \(D(w_j(u),u/4)\) are disjoint in \(V_u\)
(see Figure~\ref{fig:area}, left). Each disk has area \(\pi u^2/16\).
We apply the mean value inequality to \(|\psi_f'|^2\) on each disk
and sum over the active indices to obtain
\[
 u^2\sum_{j:\,a_j<u\leq b_j}|\psi_f'(w_j(u))|^2
 \leq\frac{16}{\pi}\iint_{V_u}|\psi_f'|^2\dm A
 =\frac{16}{\pi}\area\psi_f(V_u).
\]

\begin{figure}[htbp]
\centering
\begin{tikzpicture}[raypic,font=\footnotesize]
 \begin{scope}
  \fill[raylight] (0,1.05) rectangle (5.72,1.75);
  \foreach \y/\lab in {1.05/{3u/4},1.75/{5u/4}}{
    \draw[fine,rayink!55] (0,\y)--(5.72,\y);
    \node[left,inner sep=2.2pt] at (0,\y) {$\lab$};
  }
  \draw[fine,rayink,densely dashed] (0,1.40)--(5.72,1.40);
  \node[left,inner sep=2.2pt] at (0,1.40) {$u$};
  \node[rayink] at (2.86,2.01) {$V_u$};
  \foreach \xx in {.61,5.11}{
    \filldraw[fill=raywarm!10,draw=raywarm,line width=.75pt]
       (\xx,1.40) circle (.35);
    \draw[darkline] (\xx,.12)--(\xx,2.37);
    \fill[raywarm] (\xx,1.40) circle (1.6pt);
  }
  \node[right,rayink] at (.80,.56) {$w_i(u)$};
  \node[left,rayink] at (4.92,.56) {$w_j(u)$};
  \draw[fine,rayink] (1.25,.76)--(.69,1.31) (4.47,.76)--(5.03,1.31);
  \draw[raywarm,{Stealth[length=1.55mm]}-{Stealth[length=1.55mm]},fine]
     (.67,1.40)--(5.05,1.40)
     node[midway,fill=raylight,inner sep=1.5pt] {$\geq\pi u$};
  \draw[fine,raytip] (0,.06)--(0,2.49);
  \node[left,inner sep=2.2pt] at (0,2.41) {$\Re w$};
 \end{scope}
 \begin{scope}[xshift=6.72cm,yshift=.36cm]
  \fill[raylight] (0,0)--(4.5,2.10)--(4.5,1.26)--cycle;
  \draw[fine,rayink] (4.5,2.10)--(0,0)--(4.5,1.26);
  \draw[fine,rayink!70] (4.5,2.10)--(4.5,1.26);
  \draw[fine,gray,densely dashed] (4.5,1.26)--(4.5,0)
      (0,1.008)--(2.16,1.008)--(2.16,0) (3.60,1.008)--(3.60,0);
  \draw[fine,raytip] (0,0)--(5.39,0) node[right,inner sep=2pt] {$u$};
  \draw[fine,raytip] (0,0)--(0,2.13);
  \node[left,raywarm] at (0,1.008) {$r$};
  \draw[warmline] (2.16,1.008)--(3.60,1.008);
  \foreach \xx/\lab in {2.16/{4r/5},3.60/{4r/3}}{
    \filldraw[fill=white,draw=raywarm,line width=.8pt] (\xx,1.008) circle (1.5pt);
    \node[below,inner sep=2pt] at (\xx,0) {$\lab$};
  }
  \node[below,inner sep=2pt] at (4.5,0) {$t$};
  \node[right,rayink] at (4.5,2.10) {$5u/4$};
  \node[right,rayink] at (4.5,1.26) {$3u/4$};
 \end{scope}
\end{tikzpicture}
\caption{Left: disjoint disks at fixed $u$ on the cylinder.
Right: the contributing interval $(4r/5,4r/3)\cap(0,t]$ at fixed $r$.}\label{fig:area}
\end{figure}
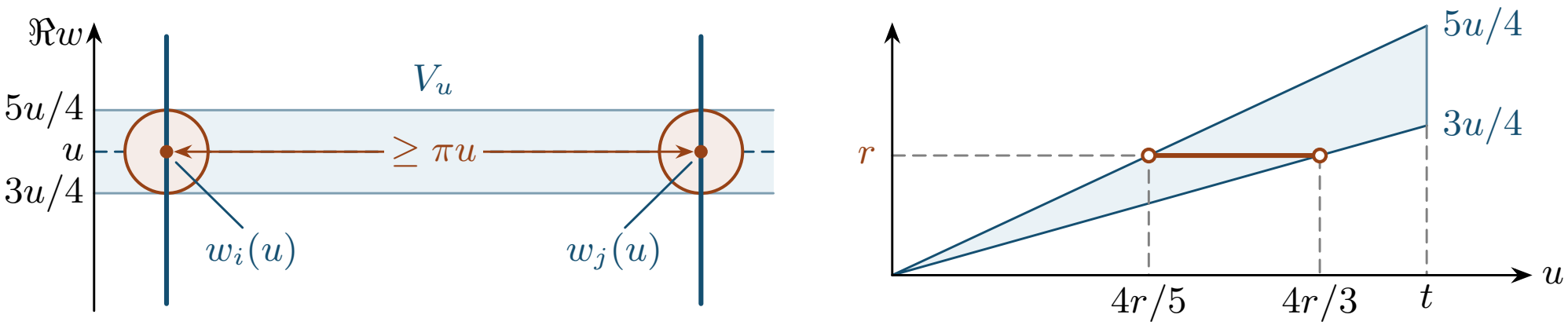

We divide the Cauchy--Schwarz bound by \(\log(b_j/a_j)\) and sum
over \(j\). Since only the active indices contribute at each \(u\),
we obtain
\[
 \sum_j\frac{s_j^2}{\log(b_j/a_j)}
 \leq C\int_0^t\area\psi_f(V_u)\,\frac{\dm u}{u}
 \leq C\log(5/3)\,\mathscr A(t).
\]
To justify the last inequality, we write \(r=G_f(z)\). Then
\(z\in\psi_f(V_u)\) if and only if \(3u/4<r<5u/4\), or equivalently
\(4r/5<u<4r/3\) (see Figure~\ref{fig:area}, right). {By Fubini's theorem}, only
points with \(0<r<2t\) contribute, each with weight at most
\(\int_{4r/5}^{4r/3}\dm u/u=\log(5/3)\). This proves \eqref{eq:cost}.

For \eqref{eq:equip}, we apply the same estimate to a single disk
\(D(w,t/4)\) with \(\Re w=t\). It then follows that
\[
t^2|\psi_f'(w)|^2\leq C\area\psi_f(V_t)\leq C\mathscr A(t).
\]
We integrate \(|\psi_f'|\) along the segment
\(\{t+2\pi i\theta:\theta\in I\}\), whose length is \(2\pi|I|\leq2\pi t\).
This bounds the length of the equipotential arc, and hence its diameter,
by \(C\sqrt{\mathscr A(t)}\).
Finally, \(\mathscr A(t)\to0\) as \(t\to0^+\), since these bounded
sets decrease to the empty set.
\end{proof}

\begin{remark}
We apply \eqref{eq:cost} to a single ray segment with
$(a_1,b_1]=(t,dt]$ and upper potential bound $dt\leq1$.
Since $\log(b_1/a_1)=\log d$, the length of $R_f(\theta,[t,dt])$
tends to zero uniformly in $\theta$ as $t\to0^+$.
This recovers a result of Benini and Lyubich \cite[Proposition~2.4]{BL},
who used hyperbolic geometry.
\end{remark}

\section{Rotation dynamics}\label{sec:rotation}

We collect the rotation estimates used below.  See \cite{DL,DLi} for more details.

\subsection{Rotation partitions}\label{sec:tiles}
For an irrational $\omega=[0;a_1,a_2,\ldots]\in(0,1)$, let
$p_m/q_m=[0;a_1,\ldots,a_m]$ be its convergents,
starting with $p_0/q_0=0/1$.

We consider only levels $m\geq1$ of the rotation
partitions, so that $q_{m+1}>q_m$ for every irrational $\omega\in(0,1)$.
Set
\[
 x_k=x_k(\omega)=-k\omega\pmod 1\quad(k\in\ints),\qquad
 \ell_m=|q_m\omega-p_m|.
\]
The determinant identity and the alternating errors imply
\begin{equation}\label{eq:cf}
 \ell_m=a_{m+2}\ell_{m+1}+\ell_{m+2}\quad\text{and}\quad
 q_{m+1}\ell_m+q_m\ell_{m+1}=1 .
\end{equation}
We will also use the best-approximation property
\[
   \|k\omega\|_{\tor}\geq\ell_m\qquad (0<k<q_{m+1},\ k\in\ints).
\]

The points of $V_m=\{x_j:0\leq j<q_{m+1}\}$ divide the phase circle
into intervals whose closures are the \emph{tiles} of $\partn_m$.
There are $q_{m+1}-q_m$ short tiles of length $\ell_m$ and $q_m$
long tiles of length $\ell_m+\ell_{m+1}$.
This is the tiling of \cite[\S 3.1]{DLi} in rotation coordinates.
Since $V_m\subset V_{m+1}$, each tile is the union of the tiles
of the next level contained in it, called its \emph{children}.

For a fixed tile $T\in\partn_m$, we write $Q=q_{m+1}$ and $d=\ell_{m+1}$.
We number its children $T_1,\ldots,T_N$ counterclockwise if
$Q\omega-p_{m+1}=d$ and clockwise if $Q\omega-p_{m+1}=-d$.
The first child is long and the others are short.  More precisely,
\[
 |T_1|=d+\ell_{m+2}\quad\text{and}\quad |T_a|=d\quad(2\leq a\leq N).
\]
Indeed, we write $y_0,\ldots,y_N$ for the successive endpoints, so
that $T_a$ runs from $y_{a-1}$ to $y_a$.  Each interior endpoint
$y_i=x_k$ is new at level $m+1$, hence $Q\leq k<q_{m+2}$.
Rotation by $Q\omega$ moves $y_i$ a distance $d$ in the chosen
direction to $x_k+Q\omega=x_{k-Q}\in V_{m+1}$. By the best-approximation
property at level $m+1$, distinct vertices of $V_{m+1}$ are at least $d$ apart.
Hence $y_i+Q\omega=y_{i+1}$ and $|T_{i+1}|=d$ for $1\leq i<N$.
We apply this identity to both endpoints of $T_a$ to obtain
\[
 T_a+Q\omega=T_{a+1}\qquad(2\leq a<N).
\]
By \eqref{eq:cf}, $|T|$ is either $a_{m+2}d+\ell_{m+2}$ or
$(a_{m+2}+1)d+\ell_{m+2}$.  Neither is a multiple of $d$, so
$T_1$ must be long.  Consequently $N=a_{m+2}$ for a short parent
and $N=a_{m+2}+1$ for a long parent.  If $N=1$, then $T=T_1$
is long at level $m+1$ and must split at the next level.

\subsection{Pseudo-Siegel disk theory}\label{sec:welding}
Suppose now that $\omega$ is of bounded type.  {By the Douady--Ghys surgery \cite{Dou}
(see also \cite[Theorem~3.1]{McM})}, \(P_\omega(z)=e^{2\pi i\omega}z+z^2\) has a Siegel disk \(Z\) at \(0\) whose boundary is a quasicircle through the critical point \(c_0\).
We choose conformal maps
\[
 \phi:\Disk\longrightarrow Z\quad\text{and}\quad
 \psi:\sph\setminus\overline Z\longrightarrow\sph\setminus\overline\Disk
\]
with $\phi(0)=0$ and $\psi(\infty)=\infty$.  By Carath\'eodory's
theorem, both extend homeomorphically to the boundary.  We  normalize them by
$\phi(1)=c_0$ and $\psi(c_0)=1$.
The linearization $\phi$ conjugates the rotation by $\omega$ on
$\overline\Disk$ to $P_\omega|_{\overline Z}$.  In particular,
for $j\geq0$, $c_j=\phi(x_j)$ is the unique point of $\partial Z$ with $P_\omega^j(c_j)=c_0$.
The welding $h:\tor\to\tor$ and its length measure $\mu$ are given by
\[
          h(x)=\psi(\phi(x)),\quad \mu(I)=|h(I)|.
\]
Thus $\mu$ is the pullback under $\phi$ of harmonic
measure on $\partial Z$ viewed from infinity.

Let $B_0$ be the component of $P_\omega^{-1}(Z)$ distinct from $Z$.
Then $
 \overline{B_0}\cap\overline Z=\{c_0\}.
$
For every $k\geq0$, the \emph{primary bubble} $B_k$ rooted at $c_k$ is the
unique component of $P_\omega^{-k}(B_0)$ with $c_k\in\partial B_k$.
Since $\overline{B_0}$ contains no critical values of
$P_\omega^k$, the map $P_\omega^k:\overline{B_k}\to
\overline{B_0}$ is a homeomorphism. In particular,
$\overline{B_k}\cap\overline Z=\{c_k\}$.
Here $c_k$ {and $\overline{B_k}$ correspond to $c_{-k}$ and the
closed primary bubble at $c_{-k}$, respectively,} in
\cite[Definition~1.2 and \S\,3.3]{DLi}.

We summarize the results of Dudko--Lyubich and Dudko--Lim
used in this paper. In \cite[\S\,3]{DLi}, the real bounds
are established under the normalization $0<\omega<1/2$.
They hold for all irrational $\omega\in(0,1)$ of bounded
type by complex conjugation, since for $\omega>1/2$,
$q_m(\omega)=q_{m-1}(1-\omega)$ for $m\geq1$ and
\cite[Theorem~3.2]{DLi} includes level zero.

\begin{theorem}\label{thm:pseudo}
For every bounded-type irrational $\omega\in(0,1)$, the following
bounds hold with absolute constants.

\smallskip
\noindent\textup{(i) Quasidisk approximation}
\cite[Theorem~1.3]{DL}.
There is a closed $K$-quasidisk $\widehat Z\supset\overline Z$, called a
\emph{pseudo-Siegel disk}, on which $P_\omega$ is injective.
\vspace{3pt}

\noindent\textup{(ii) Real bounds}
\cite[Theorem~3.2(1)--(2)]{DLi}.
For $m\geq1$ and $T\in\partn_m$,
\begin{alignat}{2}
 \mu(T')&\asymp\mu(T) &\hspace{31.5pt}&\text{if $T'\in\partn_m$ is adjacent to $T$},\label{eq:adj}\\
 \mu(S)&\asymp\mu(T) &&\text{for either end child $S$ of $T$}.\label{eq:endchild}
\end{alignat}
\noindent\textup{(iii) Primary bubbles}
{\cite[Theorem~A(2)(a)]{DLi}.}
For $m\geq1$ and $q_m\leq k<q_{m+1}$,
\[
       \diam B_k\leq C|c_k-c_{k-q_m}|.
\]
\end{theorem}

Part~\textup{(iii)} controls the diameters of the {primary bubbles}
in Proposition~\ref{prop:outer}.

Part~\textup{(ii)} gives uniform decay of harmonic measure.
Suppose a tile $T$ splits into at least two children.  Fix any
child $B$.  At least one of the two end children, say $A$, is
distinct from $B$.  By \eqref{eq:endchild}, $\mu(A)\geq\eta\mu(T)$
for some absolute $\eta\in(0,1)$.  The tiles $A$ and $B$ share
at most an endpoint.  Hence
$\mu(B)\leq(1-\eta)\mu(T)$.

By Section~\ref{sec:tiles}, every tile splits within two levels.
Thus the nested chain from $T\in\partn_m$ to any
$B\in\partn_{m+r}$ contained in $T$
has at least $\lfloor r/2\rfloor$ splits. By iteration,
\begin{equation}\label{eq:decay}
 \mu(B)\leq (1-\eta)^{\lfloor r/2\rfloor}\mu(T)
       \leq C_0\vartheta^r\mu(T),
\end{equation}
where $\vartheta=\sqrt{1-\eta}$ and $C_0=\vartheta^{-1}$.

\subsection{Almost parabolic returns}\label{sec:parabolic}
A long chain of children gives a simple model for the distribution
of $\mu$.  In the rotation coordinate the return translates the
short children by one place.  In the exterior coordinate their
lengths obey Yoccoz's inverse square law.  Compare the discussion
of parabolic fjords in \cite[\S 4.0.3]{DL}.

For maps between arcs of $\partial\Disk$, we
compute derivatives in the angular coordinate using local lifts to
$\Real$.  Write $Su=u'''/u'-\tfrac32(u''/u')^2$ for the
Schwarzian derivative.

\begin{lemma}[Yoccoz, {\cite[Lemma~4.11]{EG}}]\label{lem:yoccoz}
Let $J_1,\ldots,J_{r+1}$ be consecutive nondegenerate intervals
with disjoint interiors.  A $C^3$-diffeomorphism
\[
  u:I=\bigcup_{\nu=1}^{r}J_\nu
       \longrightarrow\bigcup_{\nu=2}^{r+1}J_\nu
\]
is called \emph{almost parabolic} if $u(J_\nu)=J_{\nu+1}$
for $1\leq\nu\leq r$ and $Su<0$ on $I$.  If its width
$\min\{|J_1|,|J_r|\}/|I|$ is at least $\sigma>0$, then
\[
 \frac{|J_\nu|}{|I|}
       \asymp_\sigma \frac{1}{\min\{\nu,r+1-\nu\}^2}
       \qquad(1\leq\nu\leq r).
\]
\end{lemma}

\begin{lemma}\label{lem:children}
If $T_1,\ldots,T_N$ are the children of $T\in\partn_m$ in order, then
\[
 \frac{\mu(T_a)}{\mu(T)}\asymp
             \frac{1}{\min\{a,N+1-a\}^2}\qquad(1\leq a\leq N).
\]
\end{lemma}

\begin{proof}
For $N\leq4$ the estimate follows from \eqref{eq:adj} and
\eqref{eq:endchild}. We may therefore assume that $N\geq5$.
Since the estimate is unchanged by reversing the order, we number
the children as in Section~\ref{sec:tiles}.
Let $Q=q_{m+1}$, $g=\psi\circ P_\omega\circ\psi^{-1}$ on
$\partial\Disk$ and $r=N-2$. We set
\[
 J_\nu=h(T_{\nu+1})\quad(1\leq\nu\leq r+1),\qquad
 I=\bigcup_{\nu=1}^{r}J_\nu,\qquad
 u=g^Q|_I .
\]
Then $I\subset h(\Int T)$. We verify the hypotheses of Lemma~\ref{lem:yoccoz}.

\smallskip
$\bullet$ \emph{The interval chain.}
By Section~\ref{sec:tiles} and $g^Q(h(x))=h(x+Q\omega)$, we have
$u(J_\nu)=h(T_{\nu+1}+Q\omega)=h(T_{\nu+2})=J_{\nu+1}$
for $1\leq\nu\leq r$.

\smallskip
$\bullet$ \emph{The width.}
By \eqref{eq:adj} and \eqref{eq:endchild},
\[
 |J_1|=\mu(T_2)\asymp\mu(T),\qquad
 |J_r|=\mu(T_{N-1})\asymp\mu(T).
\]
Since $J_1\subseteq I\subset h(T)$, we have
$|I|\asymp\mu(T)$.  Hence the width of $u$ is
bounded below by an absolute positive constant.

\smallskip
$\bullet$ \emph{The Schwarzian sign.}
We set $\Disk^*=\pl\setminus\overline\Disk$ and
$\Omega=\Disk^*\setminus\psi(\overline{B_0})$.  Since
$P_\omega^{-1}(\overline Z)=\overline Z\cup\overline{B_0}$,
the map $g:\Omega\to\Disk^*$ is an unbranched covering of degree $2$.  By Schwarz reflection, $g$ extends
analytically across each arc of $\partial\Disk$ avoiding $\psi(c_0)$.
Its derivative there is nonzero since $g$ maps the exterior side
locally to the exterior side.

By Lemma~\ref{lem:angularSchwarzian}, $Sg<0$ on
$\partial\Disk\setminus\{\psi(c_0)\}$.
On the circle, $g^{-j}(\psi(c_0))=h(x_j)\in h(V_m)$ for
$0\leq j<Q$. Since $I\cap h(V_m)=\varnothing$, $u=g^Q|_I$ is a
real-analytic diffeomorphism with $Su<0$ by the Schwarzian chain rule.

Since $|I|\asymp\mu(T)$, Lemma~\ref{lem:yoccoz} with $\nu=a-1$
and $r=N-2$ yields
\[
 \frac{\mu(T_a)}{\mu(T)}
       \asymp \frac{1}{\min\{a-1,N-a\}^2}
       \qquad (2\leq a\leq N-1).
\]
The two quantities $\min\{a-1,N-a\}$ and $\min\{a,N+1-a\}$ differ
by one, so their squares differ by at most a factor of four.
For $a=1,N$, the conclusion follows from \eqref{eq:endchild}.
\end{proof}

\section{Uniform quasiconformal reflections}\label{sec:geometry}

Fix a bounded-type irrational $\omega\in(0,1)$ and $m\geq1$.
With the notation of
Section~\ref{sec:welding}, denote
\[
 Q=q_{m+1},\quad \ell=\ell_m,\quad
 I_j=\{\phi(r x_j):0\leq r\leq1\}\quad(0\leq j<Q).
\]
Throughout this section, we assume that $Q\geq32$.
By \eqref{eq:cf}, $(2Q)^{-1}\leq \ell\leq Q^{-1}$.

The radial extension of $R_j(x)=2x_j-x$ to $\overline\Disk$ induces
the reflection $\mathcal R_j=\phi R_j\phi^{-1}$ on $\overline Z$ fixing $I_j$
pointwise.  We allow orientation-reversing quasiconformal maps
and use their continuous extensions to the boundary.

\begin{theorem}[Uniform quasiconformal reflections]\label{thm:reflection}
There exists an absolute constant $K$ such that all the reflections
$\mathcal R_j$, $0\leq j<Q$, extend to $K$-quasiconformal
involutions $S_j$ of a common Jordan domain $W=W_m\supset\overline Z$.
Moreover, there is a homeomorphism $\zeta:\tor\to\partial W$ such that
\[
          S_j\circ\zeta=\zeta\circ R_j
          \qquad (0\leq j<Q).
\]
\end{theorem}

\noindent\emph{Idea of the proof.}
In the exterior coordinate $\psi$, we extend each reflection
$g_j=hR_jh^{-1}$ by pairing quadrilaterals in a common collar
(Lemma~\ref{lem:extend}).  Above each level-$m$ exterior tile
$J=h(T)$, the collar has height comparable to $|J|$.  Since each
base spans at most three consecutive exterior tiles, we need uniform
quasisymmetry only on this scale (Lemma~\ref{lem:localRef}).

For this purpose we return to the phase circle. For each child $S$
of $T$, we choose a tile $S'$ of the same level that overlaps $R_jS$.
We measure the rank of each child from the nearer end of its parent.
The two ranks are comparable, so the inverse square law controls
the distortion of $|h(S)|/|h(T)|$ under $g_j$
(Lemma~\ref{lem:tileRef}). \vspace{3pt}

For the domain $W$ and the parametrization $\zeta$ of
Theorem~\ref{thm:reflection}, we choose a Riemann map $F:\Disk\to W$
with $F(0)=0$. In the boundary
coordinates of $F$, the parametrization $\zeta$ becomes the
orientation-preserving homeomorphism
\[
  \widehat\zeta=F^{-1}\circ\zeta:\T\to\T.
\]
By Theorem~\ref{thm:reflection}, we control the diameters of
the marked rays $I_j\subset\overline Z$ and the distribution of
their directions, uniformly for $0\leq j<Q$.  The following
proposition supplies the estimates used in Section~\ref{sec:mean}.

\begin{proposition}\label{prop:enlarged}
For some absolute constants $C>0$, $0<c_*<1/4$, $0<\delta_0\leq1$
and $0<\vartheta<1$, the domain $W=W_m(\omega)$ satisfies
\begin{equation}\label{eq:potential}
             \sup_{z\in W\setminus \overline{Z}}\log|\psi(z)|\leq C\vartheta^m .
\end{equation}
For $b_Q=c_*Q^{-1/\delta_0}$ and $v_j=\widehat\zeta(x_j)$, we have
\begin{equation}\label{eq:truncdiam}
 \diam I_j\leq C\diam F\bigl([0,(1-b_Q)v_j]\bigr)
                                  \qquad(0\leq j<Q).
\end{equation}
Moreover, for every arc $\g\subset\partial\Disk$,
\begin{equation}\label{eq:count}
 \frac1Q\#\{j<Q:v_j\in \g\}\leq C\bigl(|\g|^{\delta_0}+Q^{-1}\bigr).
\end{equation}
\end{proposition}

\subsection{Reflections in the exterior coordinate}\label{sec:ref}
A point $z=\phi(x)\in\partial Z$ has internal phase $x$ and
exterior coordinate $\psi(z)=h(x)$.  The following commutative
diagram shows how the reflection acts in each coordinate.
\[
       \begin{array}{ccccc}
          x &\xrightarrow{\ \phi\ }& \phi(x) &\xrightarrow{\ \psi\ }& h(x)\\
          {\scriptstyle R_j}\big\downarrow&&
          {\scriptstyle\mathcal R_j}\big\downarrow&&
          {\scriptstyle g_j}\big\downarrow\\
          R_jx &\xrightarrow{\ \phi\ }& \phi(R_jx)
                       &\xrightarrow{\ \psi\ }& h(R_jx).
       \end{array}
\]
In particular, $g_j$ fixes $h(x_j)$ and $h(x_j+1/2)$.
We use $I,I'\subset\tor$ for phase arcs and reserve
$I_j\subset\overline Z$ for the marked internal rays.
For any phase arc $I$,
\[
          |h(I)|=\mu(I),\qquad |g_j(h(I))|=\mu(R_jI).
\]
We call $J=h(T)$ the \emph{exterior tile} corresponding to
$T\in\partn_m$.

\begin{lemma}\label{lem:tileRef}
Let $n\geq m$ and $T\in\partn_n$.
\par\smallskip
\noindent\textup{(i)} For every phase arc $I$ overlapping $T$,
\[
       \ell_n\leq |I|\leq2\ell_n
       \quad\Longrightarrow\quad \mu(I)\asymp\mu(T).
\]
\noindent\textup{(ii)} For every child $S$ of $T$,
\[
       \frac{\mu(R_j S)}{\mu(R_j T)}
                   \asymp\frac{\mu(S)}{\mu(T)}.
\]
\end{lemma}
\begin{proof}
Since $\mu$ has no atoms, we may take all arcs in this proof to be closed.
We first prove \textup{(i)}. Since $I$ overlaps at most three
level-$n$ tiles, the upper bound follows from \eqref{eq:adj}.

For the lower bound, we mark the endpoints of $T$ and
the inner endpoint of its last child when $T$ is long.  By Section~\ref{sec:tiles},
the gaps between successive marks in $T$ have length $\ell_n$ or
$\ell_{n+1}$.  Since $I$ meets $T$ and $|I|\geq\ell_n$, it contains
a marked point $p$.  At least one of the two level-$(n+1)$ tiles
meeting at $p$ is an end child of $T$.  By \eqref{eq:endchild} and
\eqref{eq:adj}, both have mass comparable to $\mu(T)$.
We choose a side of $p$ on which $I$ extends at least $\ell_n/2$.
On this side we refine the level-$(n+1)$ tile twice. At each step
we keep the child with endpoint $p$. By \eqref{eq:endchild}, the
resulting tile $T_*\in\partn_{n+3}$ has mass comparable to $\mu(T)$.
It lies in $I$
since \eqref{eq:cf} gives
$|T_*|\leq\ell_{n+3}+\ell_{n+4}\leq\ell_{n+2}\leq\ell_n/2$.

We now prove \textup{(ii)}. We set $Q_n=q_{n+1}$ and, for each
$0\leq a<Q_n$, write $2j-a=b+kQ_n$
with $0\leq b<Q_n$.  Since $0\leq j<Q\leq Q_n$, we have
$-Q_n<2j-a<2Q_n$, so $|k|\leq1$.  Thus
$R_j(x_a)=x_{2j-a}=x_b-kQ_n\omega$, so each pair satisfies
$\|R_j(x_a)-x_b\|_{\tor}=\|kQ_n\omega\|_{\tor}\leq\ell_{n+1}$.
Since $a\mapsto b$ permutes the residues modulo $Q_n$,
\[
{d_{\mathrm H,\tor}}(R_jV_n,V_n)\leq\|Q_n\omega\|_{\tor}=\ell_{n+1}.
\]
Let $S$ be the $a$-th of the $N$ children of $T$ and $y_S$ its
midpoint.  Since each child has length between $\ell_{n+1}$ and
$2\ell_{n+1}$, the rank of $S$ from the nearer end of $T$ satisfies
\[
 r(S):=\min\{a,N+1-a\}\asymp
 1+\frac{\dist_{\tor}(y_S,V_n)}{\ell_{n+1}}.
\]
We choose $S'\in\partn_{n+1}$ overlapping $R_jS$
and let $T'$ be its parent.  Since {$y_{S'}$ and $R_jy_S$} are at
most $2\ell_{n+1}$ apart, {the Hausdorff bound above} implies that the
distances of $y_S$ and $y_{S'}$ to $V_n$ differ by at most
$3\ell_{n+1}$.  Hence $r(S')\asymp r(S)$.

Since $T'$ also overlaps $R_jT$, we apply \textup{(i)} to the
children at level $n+1$ and to their parents at level $n$.
By Lemma~\ref{lem:children},
\[
 \frac{\mu(R_jS)}{\mu(R_jT)}
 \asymp\frac{\mu(S')}{\mu(T')}
 \asymp r(S')^{-2}\asymp r(S)^{-2}
 \asymp\frac{\mu(S)}{\mu(T)}.\qedhere
\]
\end{proof}

\begin{lemma}\label{lem:localRef}
Fix $M\geq1$.  Let $I,I'$ be adjacent phase arcs with
$M^{-1}\leq\mu(I)/\mu(I')\leq M$.  If $I\cup I'$ overlaps at most
$M$ level-$m$ tiles, then
$\mu(R_jI)\asymp_M\mu(R_jI')$.
In particular, on any arc covered by $M$ 
level-$m$ exterior tiles, $g_j$ is {quasisymmetric in arclength 
with} distortion depending only on $M$.
\end{lemma}
\begin{proof}
For a tile $T$, we define $D(T)=\mu(R_jT)/\mu(T)$.
We first compare $D$ on adjacent tiles $T,T'\in\partn_n$,
$n\geq m$. By \eqref{eq:adj}, $\mu(T)\asymp\mu(T')$.

Let $y$ be the common endpoint of $R_jT$ and $R_jT'$.  We choose
level-$n$ tiles $L,L'$ containing $y$ and overlapping $R_jT,R_jT'$,
respectively. These tiles coincide or are adjacent.
Since $R_j$ preserves length, Lemma~\ref{lem:tileRef}\textup{(i)}
and \eqref{eq:adj} give
\[
 \mu(R_jT)\asymp\mu(L)\asymp\mu(L')\asymp\mu(R_jT').
\]
Hence $D(T)\asymp D(T')$. By Lemma~\ref{lem:tileRef}\textup{(ii)},
we also have $D(S)\asymp D(T)$ for every child $S$ of $T$.

We choose the \emph{first} level $n\geq m$ at which $I\cup I'$
contains a whole tile.  All level-$n$ tiles overlapping $I\cup I'$
satisfy $D(T)\asymp_M D_*$ for a common $D_*>0$.
Indeed, if $n=m$, there are at most $M$ consecutive tiles.
If $n>m$, they have at most two adjacent parents, since a third
would force a whole parent into $I\cup I'$. We therefore compare
the parents and apply Lemma~\ref{lem:tileRef}\textup{(ii)} only once,
regardless of the number of children.

We set $\mu_*=\min\{\mu(I),\mu(I')\}$.  Each level-$n$ tile contained
in $I\cup I'$ has mass at most $(1+M)\mu_*$, and each partially
covered tile borders one of these.  By \eqref{eq:adj} and
\eqref{eq:decay}, we can refine these tiles by $p=p(M)$ levels
so that every resulting tile $S$ has mass at most $\mu_*/4$.
By $p$ applications of Lemma~\ref{lem:tileRef}\textup{(ii)}, we obtain
$D(S)\asymp_M D_*$.

At this level, let $I_{\mathrm{in}}$ be the union of tiles contained
in $I$ and $I_{\mathrm{out}}$ the union of those overlapping $I$.
Then $I_{\mathrm{in}}\subset I\subset I_{\mathrm{out}}$.
The endpoints of $I$ cut at most two tiles, so
$\mu(I_{\mathrm{out}}\setminus I_{\mathrm{in}})\leq\mu_*/2\leq\mu(I)/2$.
Thus both unions have mass comparable to $\mu(I)$. We sum
$\mu(R_jS)\asymp_M D_*\mu(S)$ over the tiles in each union to obtain
\[
  D_*\mu(I)\asymp_M\mu(R_jI_{\mathrm{in}})\leq\mu(R_jI)
 \leq\mu(R_jI_{\mathrm{out}})\asymp_M D_*\mu(I).
\]
The same argument gives $\mu(R_jI')\asymp_M D_*\mu(I')$.
We divide the two estimates to cancel $D_*$. The first assertion
now follows from $\mu(I)\asymp_M\mu(I')$.

Within such an exterior arc, any two adjacent subarcs $L,L'$ of
equal length, however short, have $h$-preimages of equal mass
by {definition of $\mu$}.  Together these preimages overlap at most
$M$ level-$m$ tiles, so the first assertion gives
$|g_j(L)|\asymp_M|g_j(L')|$, the interval criterion for quasisymmetry.
\end{proof}

\subsection{The exterior collar}\label{sec:collar}
\begin{figure}[htbp]
\centering
\begin{tikzpicture}[raypic,x=1cm,y=1cm]
 \begin{scope}[shift={(0,.25)},xscale=.90]
  \fill[raylight] (0,0)--(0,.80)--(.9,1.1)--(2.2,1.67)--(4.24,1.82)
      --(5.84,1.33)--(6.9,.93)--(7.7,.80)--(7.7,0)--cycle;
  \fill[rayink!15] (2.2,0)--(2.2,1.67)--(4.24,1.82)--(4.24,0)--cycle;
  \foreach \u/\v in {.9/1.1,2.2/1.67,4.24/1.82,5.84/1.33,6.9/.93}{
     \draw[fine,black!58,densely dashed] (\u,0)--(\u,\v);
     \fill[rayink] (\u,\v) circle (1.35pt);
     \fill (\u,0) circle (1.2pt);
  }
  \draw[fine,raytip] (-.02,0)--(8.05,0) node[below] {$s$};
  \draw[fine,raytip] (0,-.08)--(0,2.32) node[above] {$\frac{\log r}{2\pi}$};
  \draw[darkline] (0,.8)--(.9,1.1)--(2.2,1.67)--(4.24,1.82)
               --(5.84,1.33)--(6.9,.93)--(7.7,.80);
  \draw[darkline] (2.2,0)--(4.24,0);
  \node[rayink] at (3.22,-.36) {$J=h(T)$};
  \node[rayink] at (3.22,2.16) {$J^+$};
  \draw[raywarm, {Stealth[length=1.5mm]}-{Stealth[length=1.5mm]}]
        (2.73,.05)--(2.73,1.66) node[midway,right,inner sep=3pt] {$\rho(w)$};
  \fill[raywarm] (2.73,0) circle (1.45pt) (2.73,1.709) circle (1.45pt);
  \node[rayink] at (5.02,.57) {$A$};
  \node at (6.54,-.36) {$\partial\Disk$};
  \node[rayink] at (6.33,2.10) {$r=e^{2\pi\rho(w)}$};
  \draw[fine,rayink] (6.33,1.82)--(6.33,1.16);
 \end{scope}
 \begin{scope}[shift={(10.42,1.11)}]
   \path[fill=raylight,even odd rule]
    (0:1.78) .. controls (1.73,1.01) and (1.32,1.38) .. (49:1.68)
       .. controls (.59,1.21) and (.33,1.81) .. (87:1.85)
       .. controls (-.46,1.89) and (-.95,1.48) .. (128:1.66)
       .. controls (-1.22,1.12) and (-1.52,.74) .. (164:1.76)
       .. controls (-1.88,.24) and (-1.93,-.44) .. (205:1.84)
       .. controls (-1.42,-1.03) and (-.84,-1.18) .. (245:1.63)
       .. controls (-.3,-1.71) and (.27,-1.8) .. (287:1.76)
       .. controls (.98,-1.55) and (1.24,-1.11) .. (322:1.60)
       .. controls (1.39,-.77) and (1.78,-.63) .. cycle
       (0,0) circle (1.02);
   \fill[rayink!27] (0:1.02)--(0:1.78)
       .. controls (1.73,1.01) and (1.32,1.38) .. (49:1.68)
       --(49:1.02) arc (49:0:1.02);
   \fill[rayink!27] (322:1.02)--(322:1.60)
       .. controls (1.39,-.77) and (1.78,-.63) .. (360:1.78)
       --(360:1.02) arc (360:322:1.02);
   \draw[darkline]
    (0:1.78) .. controls (1.73,1.01) and (1.32,1.38) .. (49:1.68)
       .. controls (.59,1.21) and (.33,1.81) .. (87:1.85)
       .. controls (-.46,1.89) and (-.95,1.48) .. (128:1.66)
       .. controls (-1.22,1.12) and (-1.52,.74) .. (164:1.76)
       .. controls (-1.88,.24) and (-1.93,-.44) .. (205:1.84)
       .. controls (-1.42,-1.03) and (-.84,-1.18) .. (245:1.63)
       .. controls (-.3,-1.71) and (.27,-1.8) .. (287:1.76)
       .. controls (.98,-1.55) and (1.24,-1.11) .. (322:1.60)
       .. controls (1.39,-.77) and (1.78,-.63) .. cycle;
   \draw[fine] (0,0) circle (1.02);
   \foreach \a/\r in {49/1.68,87/1.85,128/1.66,205/1.84,268.894/1.712,322/1.60}
      \draw[fine,black!65] (\a:1.02)--(\a:\r);
   \foreach \a/\r in {0/1.78,164/1.76}{
      \draw[warmline] (\a:1.02)--(\a:\r);
      \fill[raywarm] (\a:1.02) circle (1.5pt) (\a:\r) circle (1.5pt);
   }
   \draw[fine,raywarm] (1.78,0)--(2.08,.42);
   \node[raywarm,anchor=south,inner sep=1pt] at (2.08,.43) {$z_0^+$};
   \draw[fine,raywarm] (164:1.76)--(-2.00,.97);
   \node[raywarm,anchor=south,inner sep=1pt] at (-2.00,.98) {$z_{N/2}^+$};
   \node[rayink] at (27:.66) {$B$};
   \node[rayink] at (-23:.65) {$B'$};
   \node at (-.36,-.10) {$\Disk$};
   \draw[darkline] (322:1.02) arc (322:409:1.02);
   \fill[raywarm] (1.02,0) circle (1.5pt);
 \end{scope}
\end{tikzpicture}
\caption{The common collar $A$.  Left: logarithmic coordinates over
exterior arcs.  Right: $\widetilde g_j$ fixes the orange segments
pointwise and exchanges the regions over $B$ and $B'=g_j(B)$.}\label{fig:collar}
\end{figure}
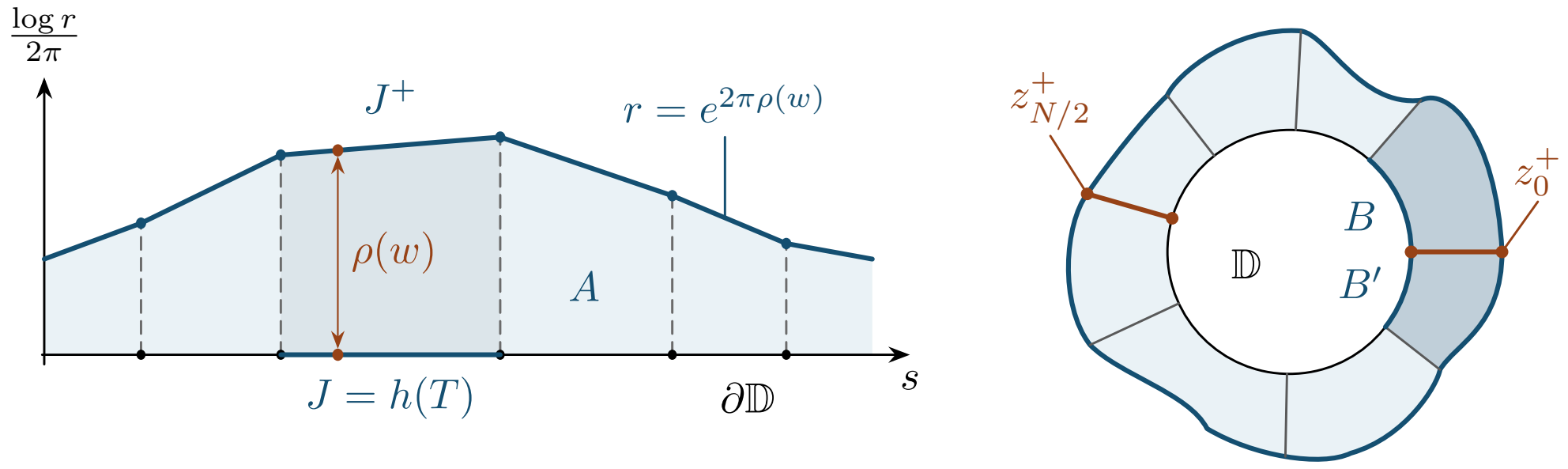

For \(w=e^{2\pi i s}\), we introduce logarithmic coordinates
\[
rw\mapsto \left(s,\frac{\log r}{2\pi}\right),
\]
in which $\partial\D$ becomes the horizontal axis. We construct the
upper boundary of the collar as the graph of a piecewise linear height
function $\rho(w)$ (Figure~\ref{fig:collar}).

The level-$m$ exterior tiles partition $\partial\Disk$.
At each vertex $v=h(x_k)$, we set $\rho(v)=\tfrac12(|J|+|J'|)$,
where $J$ and $J'$ are the two exterior tiles meeting at $v$.  Between
consecutive vertices, $\rho$ varies linearly with $s$.
By \eqref{eq:adj}, the heights at both endpoints of $J$ are
comparable to its width $|J|$.  Hence for $w\in\Int J$,
\[
          \rho(w)\asymp |J|\quad\text{and}\quad
          |d\rho/ds|\leq C.
\]

For $w\in\partial\Disk$, we set $w^+=e^{2\pi\rho(w)}w$. For an arc
$B\subset\partial\Disk$, we write $B^+=\{w^+:w\in B\}$ for the arc
above $B$. We define the open annulus $A$ and the map $\zeta$ by
\[
  A=\{rw:w\in\partial\Disk,\ 1<r<e^{2\pi\rho(w)}\},
  \qquad \zeta(x)=\psi^{-1}\bigl(h(x)^+\bigr).
\]
Let $W=W_m(\omega)$ be the bounded Jordan domain enclosed by
$\zeta(\tor)$.  Then $\zeta$ preserves orientation and
$
  \psi^{-1}(A)=W\setminus\overline Z.
$
The same $A$, $W$ and $\zeta$ work for all $0\leq j<Q$.

We record the geometry of the exterior tiles for later reference. Let $J$ be any level-$m$ exterior tile. 
For $w\in J$, we have
$|w^+|-1\asymp\rho(w)\asymp|J|$.
The bounds on $\rho$ and its slope give a uniform upper bound for
the speed of $w^+$ as $s$ varies. Conversely, radial projection onto
$\partial\Disk$ is $1$-Lipschitz outside $\Disk$ and maps
$J^+$ onto $J$. Thus
\[
 \diam J^+\asymp\dist(J^+,\partial\Disk)\asymp |J|.
\]

\subsection{Extending the reflections}\label{sec:extension}
In the $\psi$-plane, the radial cuts from the two fixed points $w$
of $g_j$ to their corresponding points $w^+$ divide $A$ into two
halves (Figure~\ref{fig:collar}, right).  We use logarithmic
coordinates (left) to map one half onto the other, then use the
inverse on the second half. We pull this map back by $\psi$ to
obtain an involution of $W\setminus\overline Z$.

\begin{lemma}\label{lem:extend}
There exists an absolute constant $K\geq1$ such that each $g_j$,
$0\leq j<Q$, extends to a $K$-quasiconformal involution
 $\widetilde g_j$ of $A$ satisfying
\[
    \widetilde g_j(w^+)=g_j(w)^+
    \qquad(w\in\partial\Disk).
\]
It fixes the two radial cuts pointwise and exchanges the open halves.
\end{lemma}
\begin{proof}
Fix $0\leq j<Q$.  We divide the phase circle into
$N=2\lfloor 1/(2\ell)\rfloor$ equal arcs starting at $x_j$, so that
$\ell\leq 1/N<2\ell$.  For $k\in\ints$, we set
\[
  z_k=h(x_j+k/N).
\]
Then $z_{k+N}=z_k$ and, since $g_j=hR_jh^{-1}$,
$g_j(z_k)=h(x_j-k/N)=z_{-k}$.  In the $\psi$-plane
the radial segments $[z_k,z_k^+]$ divide $\overline A$ into
quadrilaterals $Q_B$, each bounded by two such segments, the
intervening base $B\subset\partial\Disk$ and the arc $B^+$.
The cuts at $z_0$ and $z_{N/2}$ separate the two halves.
We pair each $Q_B$ in the first half with $Q_{B'}$ in the other,
where $B'=g_j(B)$ {(see Figure~\ref{fig:collar}, right)}.

We transfer the extension problem to the unit square.
\[
  \begin{CD}
    Q_B @>{\widetilde g_j}>> Q_{B'}\\
    @V{\Phi_B}VV @VV{\Phi_{B'}}V\\
    {[0,1]^2} @>{H_B}>> {[0,1]^2}
  \end{CD}
\]
First we construct the vertical arrows with an absolute dilatation
bound.  The map $g_j$ prescribes $H_B$ on both horizontal sides.
The key is to choose one map on each shared vertical side that
matches the horizontal distortion at both corners.  We then
extend $H_B$ across the square and glue in the $\psi$-plane.

\smallskip
\noindent\emph{Step 1. Square coordinates.}
For $rw\in Q_B$ in the $\psi$-plane, we write $w=w_0e^{2\pi i s}$,
measuring $s$ counterclockwise from the initial endpoint $w_0$
of $B$. We set $t=(\log r)/(2\pi)$. In these coordinates
we identify $Q_B$ with the region under the graph
\[
 \{(s,t):0\leq s\leq |B|,\ 0\leq t\leq\rho_B(s)\},
 \qquad \rho_B(s)=\rho(w_0e^{2\pi i s}).
\]
This change of coordinates is conformal up to orientation.

Since $|h^{-1}(B)|=1/N\in[\ell,2\ell)$, $B$ overlaps at most
three level-$m$ exterior tiles. By Lemma~\ref{lem:tileRef}\textup{(i)},
each has length comparable to $|B|$. Thus adjacent bases have
comparable lengths by \eqref{eq:adj}. The bounds on the height
function in Section~\ref{sec:collar} give $\rho_B\asymp |B|$
and $|\rho_B'|\leq C$ almost everywhere.

We rescale the base and each vertical segment to unit length. Then
\[
 \Phi_B(s,t)=(u,y)=\left(\frac{s}{|B|},\frac{t}{\rho_B(s)}\right),
 \quad
 \rho_B(s)\,D\Phi_B=
 \begin{pmatrix}
 \rho_B(s)/|B| & 0\\
 -y\rho_B'(s) & 1
 \end{pmatrix}.
\]
The matrix on the right has bounded norm and determinant comparable
to one, so the charts are uniformly quasiconformal. Adjacent charts induce the same parametrization \(y=t/\rho(w)\) on their common side, which allows us to glue the extensions constructed below.

\smallskip
\noindent\emph{Step 2. Boundary values of $H_B$.}
Let $w_B:[0,1]\to B$ be the counterclockwise linear
parametrization. Since $g_B=w_{B'}^{-1}\circ g_j\circ w_B$
exchanges the endpoints, we set, for $i=0,1$,
\[
\begin{aligned}
	H_B(u,i)&=(g_B(u),i)
	&&\text{on the horizontal sides},\\
	H_B(i,y)&=(1-i,f_{w_B(i)}(y))
	&&\text{on the vertical sides}.
\end{aligned}
\]
We choose the increasing homeomorphisms $f_z:[0,1]\to[0,1]$
below, one for each vertex $z$.

By Step~1 and Lemma~\ref{lem:localRef} with $M=6$, $g_j$ is uniformly
quasisymmetric on the union of any two adjacent bases.
For either base $B$ incident to $z$, let $B_t$ be its subarc of
length $t|B|$ starting at $z$. By Step~1 the two bases have
comparable lengths, so the two subarcs do as well.
By quasisymmetry, the ratios $p_B(t)=|g_j(B_t)|/|g_j(B)|$
for the two bases are comparable. We choose the same base $B$
for both squares and set
\[
 f_z(y)=1-f_z(1-y)=\tfrac12 p_B(2y)\asymp p_B(y)
 \qquad(0\leq y\leq1/2).
\]
On a fixed cut we take $f_z=\id$.  Here $g_j$ exchanges the incident
bases, so $p_{B'}=p_B^{-1}$.  The comparable values $p_B(y)$
and $p_{B'}(y)$ bracket $y$, hence $p_B(y)\asymp y$.

\smallskip
\noindent\emph{Step 3. Extension and gluing.}
We bisect both vertical sides. By construction, $H_B$ maps each of
the six pieces onto a piece and is uniformly quasisymmetric on each.
We consider two segments of the same length $t\leq1/2$ that start
at the common endpoint of adjacent pieces, one in each piece.
At a corner, the image lengths $p_B(t)$ and $f_z(t)$ are comparable
by Step~2. At a midpoint, they are equal by symmetry.
Lemma~\ref{lem:squaregluing} now gives uniform quasisymmetry of $H_B$
on $\partial[0,1]^2$. By Bonk \cite[Proposition~5.3(ii)]{Bonk},
$H_B$ extends across the square with an absolute dilatation bound.

On each \(Q_B\) in the first half, we define
\(\widetilde g_j=\Phi_{B'}^{-1}\circ H_B\circ\Phi_B\).
Adjacent maps share the same \(f_z\) and glue quasiconformally.
Both cuts are fixed pointwise, so we complete the involution by
using the inverse on the other half.
\end{proof}

\begin{proof}[Proof of Theorem~\ref{thm:reflection}]
For each $0\leq j<Q$, we define $S_j$ on $\overline{W}$ by
\[
  S_j=
  \begin{cases}
     \mathcal R_j &\text{on }\overline Z,\\
     \psi^{-1}\widetilde g_j\psi &\text{on }\psi^{-1}(\overline A).
  \end{cases}
\]
The formulas agree on $\partial Z$ since $g_jh=hR_j$.
The action on $\partial W$ in Lemma~\ref{lem:extend} gives
$S_j\circ\zeta=\zeta\circ R_j$ with the same $\zeta$ for all $j$.

Since $\partial Z$ is a quasicircle, it is quasiconformally
removable and has zero area, see e.g.
\cite[Corollary~2.68 and Proposition~2.69]{Lyu}.
Thus $S_j$ is quasiconformal on $W$ with the same dilatation
bound $K$ as on $W\setminus\partial Z$.
\end{proof}

\subsection{Estimate of marked internal rays}\label{sec:enlarged}

\begin{proof}[Proof of Proposition \ref{prop:enlarged}]
From the construction of $W$, we obtain that
\[
 \sup_{W\setminus\overline Z}\log|\psi|
 =2\pi\max\rho\leq C\max_{T\in\partn_m}\mu(T).
\]
By \eqref{eq:decay}, we have
$\max_{T\in\partn_m}\mu(T)\lesssim\vartheta^m$,
which proves \eqref{eq:potential}.

We define $\widehat S_j=F^{-1}\circ S_j\circ F$.  By
Theorem~\ref{thm:reflection}, each $\widehat S_j$ fixes $0$, has
dilatation at most $K$ and acts on $\partial\Disk$ as
$\widehat\zeta\circ R_j\circ\widehat\zeta^{-1}$.

\smallskip
\noindent\emph{Distribution of directions.}
For an arc $\g\subset\partial\Disk$, let $I=\widehat\zeta^{-1}(\g)$ and
$N(\g)=\#\{j<Q:v_j\in\g\}$.  Reflection
across the unit circle extends $\widehat S_j$ to a
 $K$-quasiconformal plane homeomorphism fixing $0$. By distortion theory of quasiconformal maps (e.g.
 \cite[Corollary~3.10.4]{AIM}), 
 we obtain that, with $\delta_0=1/K$,
\[
    |\widehat\zeta(R_j I)|=|\widehat S_j(\g)|\leq C|\g|^{\delta_0} .
\]
Now \(I\) contains \(N(\g)\) marks with mutual distance at least \(\ell\), so $|I|\geq(N(\g)-1)\ell$.
For $x\in\T$, we have $x\in R_j I$ exactly when $\tau(x_j)=2x_j\in x+I$.
One lift of $x+I$ under $\tau$ has length $|I|/2$.  Since the
gaps between marks are at most $2\ell$, it contains at least
$|I|/(4\ell)-1\geq(N(\g)-5)/4$ marks.  Thus every $x\in\T$ belongs to at least
$(N(\g)-5)/4$ of the arcs $R_j I$, $0\leq j<Q$.
Since $\widehat\zeta$ preserves multiplicity, we obtain by integration
\[
\begin{aligned}
 \frac{N(\g)-5}{4}
 \leq \int_{\tor}\sum_{j<Q}
       \one_{\widehat\zeta(R_j I)}(y)\dm m_{\tor}(y)
 =\sum_{j<Q}|\widehat\zeta(R_j I)|
 \leq CQ|\g|^{\delta_0}.
\end{aligned}
\]
This proves \eqref{eq:count}.

\smallskip
\noindent\emph{A common truncation depth.}
The preimage $\Delta=F^{-1}(Z)$ is an open Jordan disk with
$0\in\Delta\Subset\Disk$.  We first show that
\[
      d:=\dist(\Delta,\partial\Disk)\gtrsim Q^{-1/\delta_0}.
\]
By Carath\'eodory's theorem,
$\Psi=\psi\circ F:\Disk\setminus\overline\Delta\to A$ extends
homeomorphically to the closures, with $\Psi(\partial\Delta)=\partial\Disk$.

We choose $p=\widehat\zeta(x)$ with $\dist(p,\Delta)=d$ and five
consecutive level-$m$ tiles whose union $I$ contains $x$. We set
$E=\widehat\zeta(I)$ and $E'=\Psi(E)=h(I)^+$. Then
\[
 \diam E\gtrsim Q^{-1/\delta_0}\quad\text{and}
 \quad \diam E'\asymle\dist(E',\partial\Disk).
\]
Since $E$ contains six marked directions, the multiplicity estimate gives
$(6-5)/4=1/4\leq CQ|E|^{\delta_0}$. This proves the first bound since
$|E|\asymp\diam E$. For the second, the five exterior tiles $J$ in $h(I)$
have comparable lengths by \eqref{eq:adj}. By Section~\ref{sec:collar},
$\diam J^+\asymp\dist(J^+,\partial\Disk)\asymp|J|$.
The arcs $J^+$ form a chain, so $\diam E'$ is at most the sum of their
diameters and $\dist(E',\partial\Disk)$ is the least of their distances
to $\partial\Disk$.

We can therefore apply Lemma~\ref{lem:boundaryDistance} with an
absolute $M$. Since $p\in E$, we obtain
$d=\dist(E,\Delta)\gtrsim\diam E\gtrsim Q^{-1/\delta_0}$.
We choose an absolute $0<c_*<1/4$ such that
$b_Q=c_*Q^{-1/\delta_0}\leq d$.

\smallskip
\noindent\emph{Comparison with a truncated radius.}
Fix $j$.  We extend the $\phi$-image of the diameter fixed by $R_j$
at both ends by the $\psi^{-1}$-images of the two fixed radial cuts
of Lemma~\ref{lem:extend}.  Under $F^{-1}$ the resulting arc becomes
the closure of a crosscut of $\Disk$ fixed pointwise by $\widehat S_j$.
Its subarc from $0$ to $v_j$ contains $F^{-1}(I_j)$.

The union of this closed arc with its image under inversion
$z\mapsto z^*=1/\overline z$ is a Jordan curve $\Gamma_j$ through
$0$ and $\infty$.
The extended $\widehat S_j$ commutes with inversion, so it fixes
$\Gamma_j$ pointwise, and  is a $K$-quasiconformal reflection with respect to $\Gamma_j$.

For $0\neq z\in F^{-1}(I_j)$, the subarc of $\G_j$ from $z$ to $v_j$ avoids $0$.
Its image under inversion therefore joins $z^*$ to $v_j$ without
passing through $\infty$.  Thus $z^*,v_j,z$ occur in this order on
$\Gamma_j\setminus\{\infty\}$.  By 
\cite[Theorem~1, (6)]{Ahl}, with $r=|z|$,
\[
 |z-v_j|=r|z^*-v_j|\leq C(K)r|z^*-z|=C(K)(1-r^2)\asymle 1-r.
\]
Here $C(K)$ depends only on $K$, hence is independent of $\omega,m,j$.

Since $z\in\overline\Delta=F^{-1}(\overline Z)$, the lower bound
for the distance to $\partial\Disk$ gives $1-r\geq d\geq b_Q$.
Thus $w=rv_j$ lies on $L=[0,(1-b_Q)v_j]$
(Figure~\ref{fig:radii}, left).  The segment $[z,w]$ has bounded
hyperbolic length, since $|z-w|\asymle 1-r$ and $|u|\leq r$ on it.
Koebe distortion along $[z,w]$ and the Koebe quarter theorem on
$D(w,(1-r)/4)$ {(see \cite{Du})} give
\[
 |F(z)-F(w)|\asymle (1-r)|F'(w)|\leq16\diam F(L).
\]
Indeed, $L$ contains $w$ and has an endpoint outside this disk since
$1-b_Q>3/4$.  Since $0\in F(L)$, we obtain
$|F(z)|\asymle\diam F(L)$, proving \eqref{eq:truncdiam}.
\end{proof}

\section{A priori bounds for internal rays}\label{sec:mean}

In this section we prove the Main Lemma stated in Section~\ref{sec:apriori}.

\begin{mainlemma}
\MainLemmaStatement
\end{mainlemma}

\noindent\emph{Idea of the proof.}
Proposition~\ref{prop:enlarged} supplies all the geometric estimates
we need.  The potential bound \eqref{eq:potential} controls the
conformal radius of $W$.  By \eqref{eq:truncdiam} it suffices to
estimate the lengths of the images of truncated radii.  We use
Koebe distortion near the center and the direction count
\eqref{eq:count} to bound overlap near the boundary. We balance the
two estimates to obtain the exponent $\delta$ in \eqref{eq:meanradius}.\vspace{3pt}

Fix a bounded-type irrational $\omega\in(0,1)$.
Since $q_{m+2}\geq 2q_m$, we have $Q=q_{m+1}\geq32$ for all
sufficiently large $m$, uniformly in $\omega$.
We use the notation of Proposition~\ref{prop:enlarged} and
normalize $F:\Disk\to W$ by $F(0)=0$ and $F'(0)>0$.

\begin{lemma}\label{lem:time}
For some absolute $\kappa>0$ and all sufficiently large $m$,
\begin{equation*}
     W_m=W\subset D(0,4)\quad\text{and}\quad
     F'(0)\leq4\rho_{\lfloor\kappa m\rfloor}(\omega).
\end{equation*}
\end{lemma}
\begin{proof}
The function $P_\omega^n/\psi^{2^n}$ is holomorphic on
$\sph\setminus\overline Z$, including at infinity.
Since $P_\omega^n(\overline Z)=\overline Z\subset\overline{D(0,2)}$ and
$|\psi|=1$ on $\partial Z$, its modulus there is at most $2$.
By the maximum modulus principle, for $z\notin\overline Z$,
\[
|P_\omega^n(z)|\leq 2|\psi(z)|^{2^n}
=2\exp(2^n\log|\psi(z)|).
\] 
We choose $\kappa>0$ so that $2^\kappa\vartheta<1$ and set
$n=\lfloor\kappa m\rfloor$. By the potential bound \eqref{eq:potential},
\[
     \sup_{W\setminus \overline{Z}} |P_\omega^n|\leq 2\exp\!\left(C(2^{\kappa}\vartheta)^m\right)<4,
\]
when $m$ exceeds an absolute threshold.  Hence $P_\omega^n(W)\subset D(0,4)$
and $W\subset D(0,4)$ by the escape estimate following \eqref{eq:escape}.
It follows from Koebe's quarter theorem that $D(0,F'(0)/4)\subset W$.  By the definition
of $\rho_n$, this implies $F'(0)/4\leq\rho_n(\omega)$.
\end{proof}

\begin{proof}[Proof of the Main Lemma]
By Lemma~\ref{lem:time}, it suffices to prove that
\begin{equation}\label{eq:meanradius}
 \frac1Q\sum_{j<Q}\diam I_j
           \leq C F'(0)^\delta,\qquad \delta=\frac{\delta_0}{4+\delta_0}.
\end{equation}

We bound the diameter on the right of \eqref{eq:truncdiam} by the
length of the image of the truncated radius. This gives
\[
      \diam I_j\leq C\int_{b_Q}^1 |F'((1-t)v_j)|\dm t .
\]
Fix $0<\varepsilon<1/4$. On the initial part of each radius,
Koebe's distortion theorem gives
\[
 \int_\varepsilon^1 |F'((1-t)v_j)|\dm t
             \leq 2F'(0)\int_\varepsilon^1 t^{-3}\dm t
             \leq F'(0)/\varepsilon^2 .
\]
For $b_Q\leq t\leq\varepsilon$ and $0\leq j<Q$, we set
\[
 B_j(t)=D((1-t)v_j,t/4).
\]
To estimate the contribution from $b_Q\leq t\leq\varepsilon$,
we bound the covering multiplicity of the disks $B_j(t)$
(Figure~\ref{fig:radii}, right).

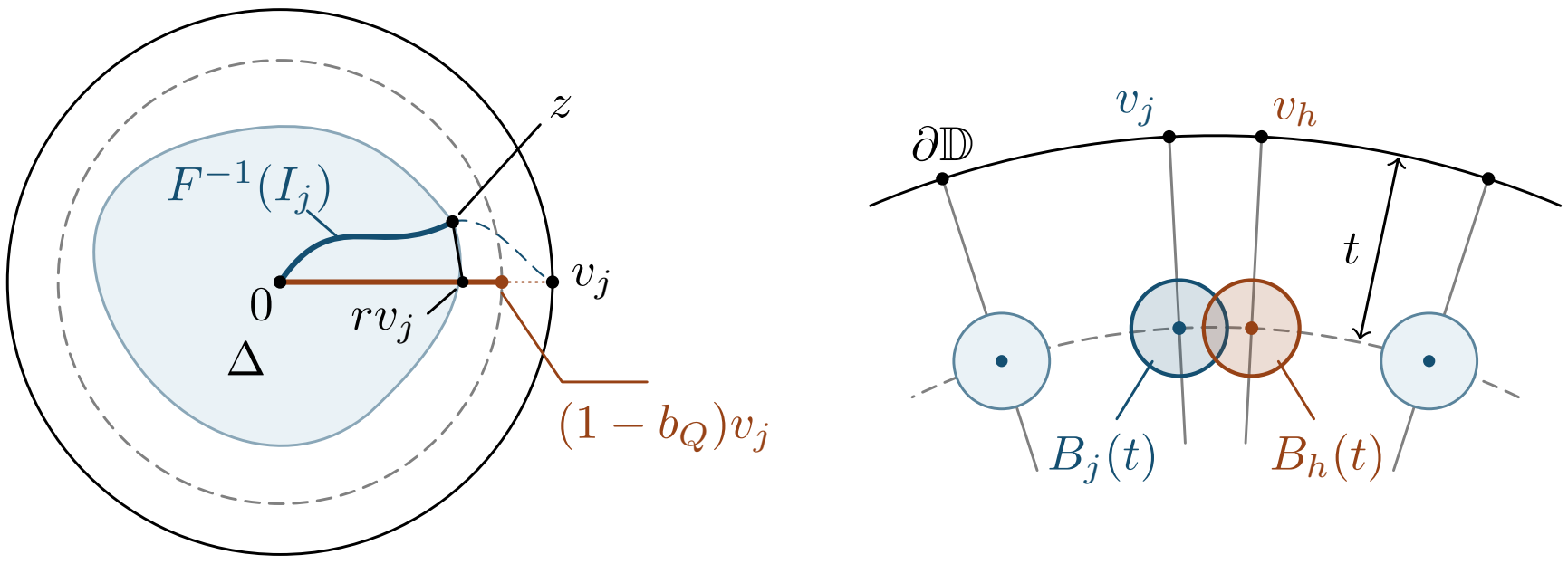
\begin{figure}[!ht]
\centering
\begin{tikzpicture}[raypic,x=1cm,y=1cm]
 \begin{scope}
  \draw[fine] (0,0) circle (1.99);
  \draw[fine,gray,densely dashed] (0,0) circle (1.62);
  \filldraw[fill=raylight,draw=rayink!50,fine]
      (1.26,.44) .. controls (.84,.98) and (.41,1.24) .. (-.34,1.10)
      .. controls (-1.49,.89) and (-1.47,.19) .. (-1.22,-.31)
      .. controls (-.84,-1.10) and (.04,-1.48) .. (.66,-.95)
      .. controls (1.02,-.61) and (1.48,-.13) .. (1.26,.44);
  \draw[warmline] (0,0)--(1.62,0);
  \draw[raywarm,densely dotted] (1.62,0)--(1.99,0);
  \draw[darkline] (0,0) .. controls (.4,.59) and (.71,.15) .. (1.26,.44);
  \draw[rayink,densely dashed] (1.26,.44) .. controls (1.55,.52)
      and (1.82,.08) .. (1.99,0);
  \draw[fine] (1.26,.44)--(1.335,0);
  \fill (0,0) circle (1.35pt) (1.26,.44) circle (1.35pt)
        (1.335,0) circle (1.2pt) (1.99,0) circle (1.35pt);
  \fill[raywarm] (1.62,0) circle (1.4pt);
  \node[below left,inner sep=1.2pt] at (0,0) {$0$};
  \draw[fine] (1.31,.50)--(1.90,1.15);
  \node at (2.05,1.28) {$z$};
  \draw[fine] (1.28,-.055)--(1.08,-.23);
  \node at (.76,-.32) {$rv_j$};
  \node[right] at (1.99,0) {$v_j$};
  \node[rayink] at (-.22,.69) {$F^{-1}(I_j)$};
  \draw[rayink,fine] (.20,.52)--(.43,.32);
  \node at (-.25,-.56) {$\Delta$};
  \draw[fine,raywarm] (1.62,-.08)--(2.06,-.73)--(2.68,-.73);
  \node[below,raywarm] at (2.81,-.74) {$(1-b_Q)v_j$};
 \end{scope}
 \begin{scope}[shift={(6.83,-5.38)}]
  \draw[fine] (67:6.45) arc (67:113:6.45);
  \draw[fine,densely dashed,gray] (64:5.05) arc (64:116:5.05);
  \foreach \a in {72,87,93,108}{
    \draw[fine,gray] (\a:4.21)--(\a:6.45);
    \fill (\a:6.45) circle (1.35pt);
  }
  \foreach \a in {72,108}{
    \filldraw[fill=raylight,draw=rayink!70,fine] (\a:5.05) circle (.35);
    \fill[rayink] (\a:5.05) circle (1.25pt);
  }
  \filldraw[fill=rayink,fill opacity=.17,draw=rayink,line width=.8pt]
       (93:5.05) circle (.35);
  \filldraw[fill=raywarm,fill opacity=.18,draw=raywarm,line width=.8pt]
       (87:5.05) circle (.35);
  \fill[rayink] (93:5.05) circle (1.4pt);
  \fill[raywarm] (87:5.05) circle (1.4pt);
  \node[above left,rayink,inner sep=2pt] at (93:6.45) {$v_j$};
  \node[above right,raywarm,inner sep=2pt] at (87:6.45) {$v_h$};
  \node[above] at (108:6.45) {$\partial\Disk$};
  \draw[rayink,fine] (-.46,4.80)--(-.72,4.38);
  \draw[raywarm,fine] (.46,4.80)--(.72,4.38);
  \node[below,rayink] at (-.82,4.41) {$B_j(t)$};
  \node[below,raywarm] at (.82,4.41) {$B_h(t)$};
  \draw[<->,fine] (78:5.07)--node[left]{$t$}(78:6.43);
 \end{scope}
\end{tikzpicture}
\caption{Two uses of the common Riemann disk.  Left: the shaded region
is $\Delta=F^{-1}(Z)$.  We compare $z\in F^{-1}(I_j)$ with $rv_j$,
$r=|z|$, on the truncated radius.
Right: a magnified sector at depth $t$.  Overlap of two disks of
radius $t/4$ forces their directions to be close.}\label{fig:radii}
\end{figure}

If $B_j(t)$ and $B_h(t)$ meet, then
$|v_j-v_h|\leq t/(2(1-t))\leq t$.
{Since $\|v_j-v_h\|_{\tor}\leq |v_j-v_h|/4\leq t/4$,
the directions of all disks containing a given point lie in an arc
of length $t/2$ centered at any one of them.}
Since \(t\geq b_Q=c_*Q^{-1/\delta_0}\), we have \(1\leq c_*^{-\delta_0}Qt^{\delta_0}\). Thus by \eqref{eq:count}, the covering multiplicity is at most
\[
C(Qt^{\delta_0}+1)\leq C(1+c_*^{-\delta_0})Qt^{\delta_0}=C_*Qt^{\delta_0}.
\] 

By the mean value inequality for $|F'|^2$ and univalence of $F$,
\[
 t^2|F'((1-t)v_j)|^2
 \leq\frac{16}{\pi}\iint_{B_j(t)}|F'|^2\dm A
 =\frac{16}{\pi}\area F(B_j(t)).
\]
Since $F$ preserves covering multiplicity and
$W\subset D(0,4)$ by Lemma~\ref{lem:time}, we obtain
\[
\begin{aligned}
 \frac{t^2}{Q}\sum_{j<Q}|F'((1-t)v_j)|^2
 \leq\frac{16}{\pi Q}\sum_{j<Q}\area F(B_j(t))
 \leq\frac{16C_*}{\pi}t^{\delta_0}\area W
 \leq256C_*t^{\delta_0}.
\end{aligned}
\]
By Cauchy--Schwarz and the preceding area estimate, for
$b_Q\leq t\leq\varepsilon$, we have
\[
\begin{aligned}
 \left(\frac{t}{Q}\sum_{j<Q}|F'((1-t)v_j)|\right)^2
 \leq \frac{t^2}{Q}\sum_{j<Q}|F'((1-t)v_j)|^2\leq 256C_*t^{\delta_0}.
\end{aligned}
\]
We average the integral bound for $\diam I_j$ over $j$. We use the
preceding estimate for $t\leq\varepsilon$ and the Koebe estimate
for $t\geq\varepsilon$. Thus
\[
\begin{aligned}
 \frac1Q\sum_{j<Q}\diam I_j
 &\leq C\int_{b_Q}^1
       \frac1Q\sum_{j<Q}|F'((1-t)v_j)|\dm t\\
 &\leq C\left(\frac{F'(0)}{\varepsilon^2}
       +16\sqrt{C_*}\int_0^\varepsilon
       t^{\delta_0/2-1}\dm t\right)\\
 &\leq C_1\left(\frac{F'(0)}{\varepsilon^2}
       +\varepsilon^{\delta_0/2}\right),
\end{aligned}
\]
where $C_1$ is an absolute constant. If $b_Q\geq\varepsilon$,
the Koebe estimate alone suffices.

We balance the two terms by choosing $\varepsilon=F'(0)^{2/(4+\delta_0)}$.
This gives \eqref{eq:meanradius} when $\varepsilon<1/4$.
Otherwise $F'(0)^\delta=\varepsilon^{\delta_0/2}\geq 4^{-\delta_0/2}$,
so \eqref{eq:meanradius} follows from $\diam I_j\leq4$
after increasing the constant.
\end{proof}

\section{Short chains and circular order at the Cremer point}\label{sec:outside}

We return to the Cremer polynomial $P=P_\alpha$, with
$\alpha\in(0,1)$. For each $k\geq0$, we construct a connection
joining $0$ to $R_P(\theta_k,2^{-k})$ on a pullback of
the fixed external ray.
We use the \hyperref[lem:main]{Main Lemma} to show that these
connections are \emph{short on average}. We also show that the
correspondence $x_k\mapsto\theta_k$ \emph{preserves circular order}.

In Section~\ref{sec:landing}, we will use these two properties
to trap the tails of entire intervals of external rays near $0$.

We write $\Imp=\Imp_P$. Since the filled Julia set equals $J(P)$
and has empty interior, every subcontinuum of $J(P)$
is full, and any two such continua that meet have connected intersection
\cite[\S\,3]{BO}.

\subsection{Internal connections}\label{sec:limit}
Let $\iota(z)=2c-z$ be the involution exchanging the two preimages
of each regular value of $P$.  Thus $P\circ\iota=P$.
Let $(\alpha_n)$ be any sequence of bounded-type irrationals
in $(0,1)$ converging to $\alpha$. Set
\[
 P_n=P_{\alpha_n},\quad
 c_{n,0}=-e^{2\pi i\alpha_n}/2,\quad
 \iota_n(z)=2c_{n,0}-z.
\]
Let $Z_n$ be the Siegel disk of $P_n$ at $0$ and $\phi_n$ its
normalized linearization as in Section~\ref{sec:welding}.
Since $\overline{Z_n}\subset\overline{D(0,2)}$, we may assume
after passing to a subsequence that $\overline{Z_n}\to H$ in the
Hausdorff metric.

\begin{lemma}\label{lem:H}
The continuum $H\subset J(P)$ contains $0,c$ and satisfies
\[
        P(H)=H\quad\text{and}\quad H\cap\iota(H)=\{c\}.
\]
In particular $P|_H$ is a homeomorphism.
\end{lemma}
\begin{proof}
Since $0,c_{n,0}\in\overline{Z_n}$ and
$P_n(\overline{Z_n})=\overline{Z_n}$, the Hausdorff limit $H$
is a continuum containing $0,c$ and satisfies $P(H)=H$.
Thus every point of $H$ has bounded orbit and belongs to the filled
Julia set, which for $P$ equals $J(P)$.

Let $\widehat Z_n\supset\overline{Z_n}$ be the closed pseudo-Siegel disks
of Theorem~\ref{thm:pseudo}\textup{(i)}.
As in the proof of \cite[Theorem~11.2]{DL}, after passing to a
further subsequence, the disks $\widehat Z_n$ have a
quasiconformal limit $\widehat Z$ on which $P$
is injective. Since $H\subset\widehat Z$, the restriction
$P|_H$ is a homeomorphism.
Finally, if $z,\iota(z)\in H$, injectivity gives $z=\iota(z)=c$.
Hence $H\cap\iota(H)=\{c\}$.
\end{proof}

We write \(c_k=(P|_H)^{-k}(c)\) for \(k\ge 0\), so \(c_0=c\). The points \(c_k\) are pairwise distinct and none of them equals \(0\). 
For the approximating rotation numbers we set
\[
x_{n,k}\equiv -k\alpha_n \pmod{\mathbb Z}.
\]
For each fixed \(k\ge 0\), compactness and injectivity yield
\begin{equation}\label{eq:pconv}
   c_{n,k}:=(P_n|_{\partial Z_n})^{-k}(c_{n,0})=\phi_n(x_{n,k})
                   \longrightarrow c_k .
\end{equation}
Indeed, every limit point lies in \(H\) and is mapped to \(c\) by \(P^k\), hence equals \(c_k\).

We next show that the radii defined in \eqref{eq:escape} satisfy
\[
    \rho_N(\alpha_n)\rightarrow 0
    \quad\text{as}\quad \min\{N,n\}\to\infty.
\]
Given $\varepsilon>0$, we choose $z\in D(0,\varepsilon)$ and $N_0$
such that $|P^{N_0}(z)|>4$. This is possible since $0\in J(P)$.
For all sufficiently large $n$, we still have $|P_n^{N_0}(z)|>4$,
so $\rho_N(\alpha_n)\leq |z|<\varepsilon$ for every $N\geq N_0$.

Let \(I_{n,j}\) be the marked internal ray from \(0\) to \(c_{n,j}\). All these rays lie in \(\overline{D(0,2)}\). After passing to a diagonal subsequence, we may assume that \(I_{n,j}\to E_j\) in the Hausdorff metric for every fixed \(j\ge0\). By \eqref{eq:pconv}, \(E_j\subset H\) is a continuum joining \(0\) to \(c_j\). We set \(d_j=\diam E_j\).
\begin{proposition}\label{prop:mean}
For $Q=q_{m+1}(\alpha)$, we have
\[
                \frac1Q\sum_{j<Q}d_j\rightarrow0
                                     \quad\text{as}\quad m\to \infty.
\]
\end{proposition}
\begin{proof}
Fix $m\geq m_*$. Then the first $m+1$
continued fraction coefficients of $\alpha_n$ and $\alpha$
eventually agree. Thus $q_{m+1}(\alpha_n)=Q$ for all sufficiently
large $n$.

By continuity of diameter and the uniformity of the
\hyperref[lem:main]{Main Lemma},
\[
 \frac1Q\sum_{j<Q}d_j
{=\lim_{n\to\infty}\frac1Q\sum_{j<Q}\diam I_{n,j}}
 \leq C\liminf_{n\to\infty}\rho_{\lfloor\kappa m\rfloor}(\alpha_n)^\delta .
\]
By the convergence of the escape radii established above, the
right-hand side tends to zero as $m\to\infty$.
\end{proof}

\subsection{External connections and marked chains}
The polynomial $P_\alpha$ has a unique repelling fixed point $\beta=1-e^{2\pi i\alpha}$.

\begin{lemma}\label{lem:chain}
Let $A_0=\iota H$ and $b_0^*=\iota(c_1)$.  There is a continuum
$X\subset J(P)\setminus H$ containing $\beta$ with $X\cap A_0=\{b_0^*\}$.
Thus $L=A_0\cup X$ is a continuum joining $c$ to $\beta$ in $J(P)$
with $L\cap H=\{c\}$.
\end{lemma}

\begin{proof}
We set \(E=H\cup A_0=P^{-1}(H)\). Then \(P(b_0^*)=c\) and
\(b_0^*\in A_0\setminus H\). Since \(P(c)\in H\setminus\{c\}\)
and \(A_0\cap H=\{c\}\), we have \(P(c)\notin A_0\).
On a simply connected neighborhood of \(A_0\) avoiding \(P(c)\),
we choose the inverse branch \(\varphi_0\) sending \(c\) to \(b_0^*\).
We set \(A_1=\varphi_0(A_0)\) and \(b_1^*=\varphi_0(b_0^*)\).
Then \(A_1\cap E=\{b_0^*\}\), since every point in this intersection
maps into \(A_0\cap H=\{c\}\).
Inductively, suppose the continuum \(A_s\subset J(P)\setminus H\) contains \(b_{s-1}^*\) and \(b_s^*\) with \(P(b_s^*)=b_{s-1}^*\). By fullness, \(A_s\) admits a simply connected neighborhood disjoint from \(H\). Let \(\varphi_s\) be the inverse branch on this neighborhood sending \(b_{s-1}^*\) to \(b_s^*\), and set
\[
          A_{s+1}=\varphi_s(A_s),\qquad b_{s+1}^*=\varphi_s(b_s^*).
\]
Then \(b_s^*\in A_s\cap A_{s+1}\) and \(A_{s+1}\subset J(P)\setminus E\), since \(P(A_{s+1})=A_s\) and \(P(E)=H\).

Fix a simply connected neighborhood $V$ of $A_1$ disjoint from $H$.
Since $c\in H$ and $P(H)=H$, all finite critical values of every
iterate of $P$ lie in $H$.  Thus for each $s\geq1$, $A_s$ is the
image of $A_1$ under a univalent branch of $P^{-(s-1)}$ on $V$.
Since $V$ meets $J(P)$, $\diam A_s\to0$ by the Shrinking Lemma
\cite[Appendix~2, \S\,12.1]{LM}.
For $s\geq2$ and $z\in A_s$, we have $P(z)\in A_{s-1}$.
Since $b_{s-1}^*\in A_s\cap A_{s-1}$, we obtain
\[
        |P(z)-z|\leq\diam A_s+\diam A_{s-1}\longrightarrow0 .
\]
Thus
\[
 \bigcap_{N\geq1}\overline{\bigcup_{s\geq N}A_s}
 \subseteq \operatorname{Fix}(P)=\{0,\beta\}.
\]

The set $X=\overline{\bigcup_{s\geq1}A_s}$ is a continuum.
Since $A_s$ avoids $E$ for $s\geq2$, we have
\[
             \{b_0^*\}\subseteq X\cap E\subseteq\{b_0^*,0,\beta\}.
\]
{As $X$ and $E$ are subcontinua of $J(P)$, $X\cap E$ is connected.}
Hence $X\cap E=\{b_0^*\}$, which excludes $0$ from $X$.
By compactness of $J(P)$ we obtain $A_s\to\{\beta\}$ in the Hausdorff
metric.  Thus $\beta\in X$, and $L=A_0\cup X$ has the required
properties.
\end{proof}

By \cite[\S 18]{M2}, the external ray $R_P(0)$ lands at $\beta$. The $0$-th \emph{marked chain} is
\[L^+_0:=L\cup R_P(0,[0,1]).\]
Fix any $k\geq0$.  Since the {finite} critical values of $P^k$ lie in $H\setminus\{c\}$ and
$L_0^+$ meets $H$ only at $c$, the inverse branch
$\sigma_k$ of $P^k$ taking $c$ to $c_k$ is defined on a simply
connected neighborhood of $L_0^+$.  The \emph{$k$-th marked chain} is
\[
 L_k^+=\sigma_k(L_0^+)=L_k\cup {\mathcal E_k},\quad\text{with }
 L_k=\sigma_k(L)=H_k^*\cup X_k,
\]
where $H_k^*=\sigma_k(A_0)$, $X_k=\sigma_k(X)$ and
${\mathcal E_k}=\sigma_k(R_P(0,[0,1]))$.
From Lemma \ref{lem:chain}, we conclude that for every $k\geq0$,
\begin{equation}\label{eq:1}
H_k^*\cap H=\{c_k\},\quad (X_k\cup {\mathcal E_k})\cap H_k^*=\{\sigma_k(b_0^*)\},\quad (X_k\cup {\mathcal E_k})\cap H=\emptyset.
\end{equation}
Moreover, ${\mathcal E_k}=R_P(\theta_k,[0,2^{-k}])$.
On the $0$-th chain $L_0^+$, we have $P\circ\sigma_{k+1}=\sigma_k$ by uniqueness
of the inverse branch taking $c$ to $c_k$. Thus $\theta_0=0$ and
$\tau(\theta_{k+1})=\theta_k$. We denote by $\beta_k$ the landing
point of $R_P(\theta_k)$, {the unique point of $\mathcal E_k\cap L_k$.}

\subsection{Mean diameter of marked chains}\label{sec:outermean}
For each $k\geq0$, let $D_k$ denote the diameter of the $k$-th marked chain.
\begin{proposition}\label{prop:outer}

There are a constant $C$ and numbers $r_k\to0$, independent of $m$,
such that for $m\geq1$, $q=q_m(\alpha)$ and $Q=q_{m+1}(\alpha)$,
\[
       D_k\leq C(d_k+d_{k-q})+r_k
\]
for every $q\leq k<Q$. In particular, we have
\[
                    \sum_{k=q}^{Q-1}D_k=o(Q).
\]
\end{proposition}

\begin{proof}
By \eqref{eq:1}, there exists a
simply connected neighborhood $V$ of $X\cup \mathcal E_0$ disjoint
from $H$.  Since $V$ contains no critical values of $P^k$,
the restriction $\sigma_k|_{X\cup \mathcal E_0}$ extends to a univalent
branch of $P^{-k}$ on $V$.
We choose a domain $V'\Subset V$ containing $X\cup\mathcal E_0$.
By the Shrinking Lemma,
\[
 r_k:=\diam(X_k\cup\mathcal E_k)=\diam\sigma_k(X\cup\mathcal E_0)\rightarrow0 .
\]
The union $X_k\cup\mathcal E_k$ meets $H_k^*$ at one point
by \eqref{eq:1}, so
\[
       D_k=\diam(L_k^+)\leq\diam H_k^*+r_k .
\]

For fixed $k\geq0$, the primary bubble $B_{n,k}$ of $P_n$ rooted at $c_{n,k}$ satisfies
\begin{equation}\label{eq:childlimit}
 \overline{B_{n,k}}\cap\overline{Z_n}=\{c_{n,k}\}\quad\text{and}\quad
 \overline{B_{n,k}}\xrightarrow[n\to\infty]{\dH}H_k^*.
\end{equation}
By Section~\ref{sec:welding}, only the convergence remains to be proved.
For $k=0$, we have $\overline{B_{n,0}}=\iota_n(\overline{Z_n})
\xrightarrow{\dH}\iota(H)=H_0^*$. We choose Jordan domains
$H_0^*\Subset U_k\Subset V_k$ with $\sigma_k$ defined near $\overline V_k$.
Since $P_n^k\circ\sigma_k\to\id$ uniformly on $\overline{V_k}$,
Rouch\'e's theorem yields inverse branches $\sigma_{n,k}$ of $P_n^k$
converging uniformly to $\sigma_k$ on $U_k$.
For large $n$, we have $\overline{B_{n,0}}\subset U_k$.
By \eqref{eq:pconv} and local injectivity near $c_k$,
$\sigma_{n,k}(c_{n,0})=c_{n,k}$ for all such $n$. It follows that
$\overline{B_{n,k}}=\sigma_{n,k}(\overline{B_{n,0}})
\xrightarrow{\dH}\sigma_k(H_0^*)=H_k^*$.

Fix $m$ and $q\leq k<Q$.  For all sufficiently large $n$,
$q_m(\alpha_n)=q$ and $q_{m+1}(\alpha_n)=Q$.
By Theorem~\ref{thm:pseudo}\textup{(iii)},
\[
\diam B_{n,k}\le C|c_{n,k}-c_{n,k-q}|,
\]
with \(C\) independent of \(n,m,k\). Then \eqref{eq:pconv}, \eqref{eq:childlimit} and $|c_j|\le d_j$ together imply 
\[
  \diam H_k^*\le C|c_k-c_{k-q}|\le C(d_k+d_{k-q}).
\]
Since $D_k\leq\diam H_k^*+r_k$, the first assertion follows.
We sum over $q\leq k<Q$ and use Proposition~\ref{prop:mean} and
$\sum_{k<Q}r_k=o(Q)$ to conclude.
\end{proof}

\subsection{Circular order and the rotation code}\label{sec:order}

Each marked chain $L_k^+$ determines two angles in $\T$: the phase
$x_k=-k\alpha\,(\bmod 1)$, which corresponds to $c_k$ by \eqref{eq:pconv},
and the external angle $\theta_k$.

\begin{lemma}\label{lem:order}
The correspondence $x_k\mapsto\theta_k$ is injective and cyclic-order preserving.
\end{lemma}
\begin{proof}
If \(L_k\) and \(L_l\) met for \(k\ne l\), their union would be a subcontinuum of \(J(P)\), so its intersection with \(H\) would be connected. This contradicts \eqref{eq:1}, as \((L_k\cup L_l)\cap H=\{c_k,c_l\}\) with \(c_k\ne c_l\). Hence the \(L_k\) are pairwise disjoint. Consequently, the landing points \(\beta_k\) are pairwise distinct, and so are the angles \(\theta_k\).

Fix three distinct indices $k_1,k_2,k_3$ and choose $0<t<\min_i 2^{-k_i}$.
Since $\overline{Z_n}\to H$, we have
$\overline{Z_n}\subset{\Omega_P(t)}$ for large $n$.
For each of the three indices $k$ we construct an arc from
$c_{n,k}=\phi_n(x_{n,k})$ to $R_P(\theta_k,t)$ with interior in
the annulus $\Omega_P(t)\setminus\overline{Z_n}$.

In $L_k^+=H_k^*\cup X_k\cup {\mathcal E_k}$, we replace $H_k^*$ by
$\overline{B_{n,k}}$ and thicken $X_k$ to its open
$\varepsilon$-neighborhood $X_k^\varepsilon$.
By \eqref{eq:1} and \eqref{eq:childlimit}, for small $\varepsilon$
and then large $n$ the three modified chains are disjoint and each
meets $\overline{Z_n}$ only at its root $c_{n,k}$.
Since $H_k^*$ meets $X_k$, the open sets $B_{n,k}$ and
$X_k^\varepsilon$ overlap and lie in $\Omega_P(t)$.
We join $c_{n,k}$ to a point of $B_{n,k}\cap X_k^\varepsilon$
by an arc whose interior lies in $B_{n,k}$. We continue through
$X_k^\varepsilon$ to $\beta_k$ and then along $\mathcal E_k$ to
$R_P(\theta_k,t)$. Each resulting path contains the desired arc.

The endpoints have the same counterclockwise order on both
boundaries of the annulus.  
By the linearization $\phi_n$ and the B\"ottcher coordinate $\chi_P$,
the phase angles $x_{n,k_i}$
and the external angles $\theta_{k_i}$ thus have the same circular order.  This order
persists as $x_{n,k}\to x_k$ since the limits are distinct.
\end{proof}

In particular, $\theta_1=1/2$ since
$\tau(\theta_1)=\theta_0=0$ and $\theta_1\ne\theta_0$.
Since $x_1=1-\alpha$, Lemma~\ref{lem:order} implies that
\[
 x_k\in[1-\alpha,1)
 \quad\Longleftrightarrow\quad
 \theta_k\in[1/2,1).
\]

We now relate the external angle $\theta_k$ to the angle
$\Theta_\alpha(x_k)$ defined by the rotation code in
Section~\ref{sec:intro}.
We will show that their binary expansions agree in
the first $k$ digits and that $\theta_k$ lies strictly
inside the jump of $\Theta_\alpha$ at $x_k$.

For $0\leq x<1$, we have
\[
 \frac1N\sum_{j=1}^N\epsilon_j(x)
 =\frac{\lfloor x+N\alpha\rfloor}{N}
 \longrightarrow\alpha.
\]
Thus both digits occur infinitely often.
In particular, since $\epsilon_1(0)=0$, we have
\[
             0<a:=\Theta_\alpha(0)<1/2.
\]
We extend $\Theta_\alpha$ to $\Real$ by
$\Theta_\alpha(x+1)=\Theta_\alpha(x)+1$
and take $x_k,\theta_k\in[0,1)$.

\begin{lemma}\label{lem:binary}
For $k\geq1$ {the terminating binary expansion} of $\theta_k$ is
\[
                  \theta_k=\sum_{j=1}^k2^{-j}\epsilon_j(x_k).
\]
The lift $\Theta_\alpha$ is strictly increasing and right continuous.
For $k\geq0$ its two values at a jump are
\[
 \Theta_\alpha(x_k-)=\theta_k-2^{-k}(1/2-a)\quad\text{and}\quad
 \Theta_\alpha(x_k)=\theta_k+2^{-k}a .
\]
\end{lemma}
\begin{proof}
For $1\leq j\leq k$, we have $\tau^{j-1}(\theta_k)=\theta_{k-j+1}$.
By the correspondence between the two partitions established above,
the $j$-th binary digit of $\theta_k$ is
\[
 \one_{[1/2,1)}(\theta_{k-j+1})
   =\one_{[1-\alpha,1)}(x_{k-j+1})=\epsilon_j(x_k).
\]
Since $\tau^k(\theta_k)=0$, all later digits in the terminating
expansion vanish. Since $x_k+k\alpha=0\bmod 1$, the remaining digits of
$\Theta_\alpha(x_k)$ satisfy $\epsilon_{k+j}(x_k)=\epsilon_j(0)$
for $j\geq1$.  Their contribution is $2^{-k}a$, so
$\Theta_\alpha(x_k)=\theta_k+2^{-k}a$.  This also holds for $k=0$.

For \(0\le x<1\), we have
$\epsilon_j(x)=\lfloor x+j\alpha\rfloor-\lfloor x+(j-1)\alpha\rfloor$.
We collect terms in the series for $\Theta_\alpha(x)$ and use the identity
\[
 \lfloor x+j\alpha\rfloor
 =\lfloor j\alpha\rfloor+\one_{[x_j,1)}(x).
\]
This gives
\begin{equation}\label{eq:step}
 \Theta_\alpha(x)
 =\sum_{j\geq1}2^{-j-1}\lfloor x+j\alpha\rfloor
 =a+\sum_{\substack{j\geq1\\x_j\leq x}}2^{-j-1}.
\end{equation}
By uniform convergence, $\Theta_\alpha$ is right continuous
and has a jump of size $2^{-j-1}$ at each $x_j$, $j\geq1$.
The density of these points implies strict monotonicity.
Since $\sum_{j\geq1}2^{-j-1}=1/2$, we have
\[
 \Theta_\alpha(0-)=\Theta_\alpha(1-)-1=a-1/2.
\]
Thus the jump at $x_k$ has size $2^{-k-1}$ for every
$k\geq0$, and the formula for the left limit follows.
\end{proof}

\begin{figure}[htbp]
\centering
\begin{tikzpicture}[raypic,x=1cm,y=1cm]
 \definecolor{arcfirst}{RGB}{207,91,16}
 \definecolor{arcmiddle}{RGB}{20,89,151}
 \definecolor{arclast}{RGB}{0,126,98}
 \tikzset{arcpart/.style={line width=2.4pt,line cap=butt}}
 \fill[black!8] (.65,-.14) rectangle (5.45,.14)
                (8.85,-.14) rectangle (11.25,.14);
 \foreach \y/\a in {1.16/x,0/\theta}{
   \draw[fine,gray] (0,\y)--(12,\y);
   \node[left] at (-.12,\y) {$\a$};
 }
 \draw[darkline] (5.45,1.16)--(11.25,1.16);
 \foreach \x/\a in {5.45/k,11.25/l}{
   \node[above] at (\x,1.16) {$x_{\a}$};
   \draw[raytip,fine,gray] (\x,1.02)--(\x,.13);
   \node[below,inner sep=5pt] at (\x,0) {$\Theta_\alpha(x_{\a})$};
 }
 \fill[rayink] (5.45,1.16) circle (2pt);
 \filldraw[draw=rayink,fill=white,line width=.8pt] (11.25,1.16) circle (1.85pt);
 \foreach \x/\a in {.65/k,8.85/l}{
   \node[below,inner sep=5pt] at (\x,0) {$\Theta_\alpha(x_{\a}-)$};
 }
 \draw[arcpart,arcfirst]  (3.85,0)--(5.45,0);
 \draw[arcpart,arcmiddle] (5.45,0)--(8.85,0);
 \draw[arcpart,arclast]   (8.85,0)--(10.45,0);
 \foreach \x in {.65,8.85}
    \draw[fine,black!70] (\x,-.14)--(\x,.14);
 \foreach \x in {5.45,11.25}
    \fill[rayink] (\x,0) circle (1.85pt);
 \foreach \x/\a in {3.85/k,10.45/l}{
    \node[above] at (\x,.10) {$\theta_{\a}$};
    \filldraw[draw=black!85,fill=white,line width=.8pt] (\x,0) circle (2.1pt);
 }
\end{tikzpicture}
\caption{The three terms in the formula for $|(\theta_k,\theta_l)|$
appear in orange, blue and green, respectively.  The two jumps are shaded.}\label{fig:jumps}
\end{figure}
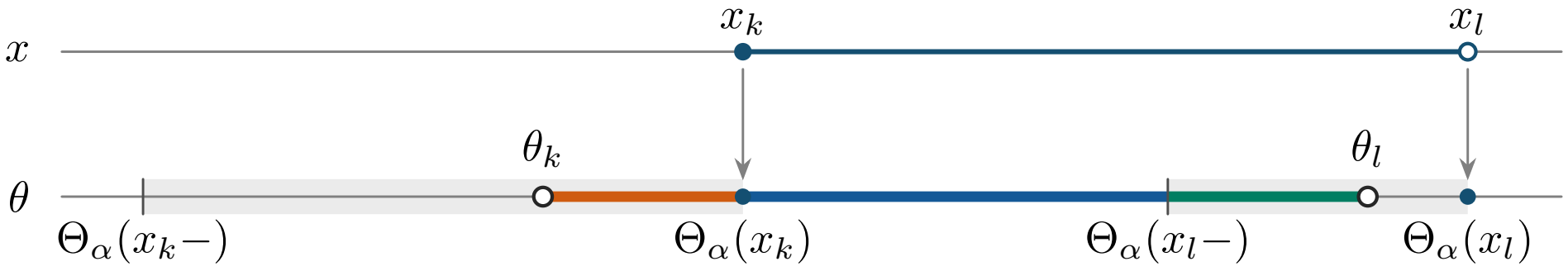

On both circles $(u,v)$ denotes the positively oriented arc from $u$ to $v$.
For $k\ne l$, we choose lifts with $x_k<x_l<x_k+1$ and $\theta_k,\theta_l$
in the corresponding jumps.  By Lemma~\ref{lem:binary} and
\eqref{eq:step}, we obtain (see Figure~\ref{fig:jumps})
\begin{equation*}
\begin{array}{@{}r@{\;}c@{\;}c@{\:}c@{\:}c@{\:}c@{\:}c@{}}
 |(\theta_k,\theta_l)|
  &=& (\Theta_\alpha(x_k)-\theta_k)
  &+& (\Theta_\alpha(x_l-)-\Theta_\alpha(x_k))
  &+& (\theta_l-\Theta_\alpha(x_l-))\\[3pt]
  &=& 2^{-k}a
  &+& \displaystyle\sum_{\substack{s\geq0\\x_s\in(x_k,x_l)}}2^{-s-1}
  &+& 2^{-l}(1/2-a).
\end{array}
\end{equation*}
The sum includes $s=0$ precisely when the phase arc crosses zero.
Each term of the sum gives a lower bound for the length of the arc. Thus
\begin{equation}\label{eq:arc}
 x_s\in(x_k,x_l)\quad\Longrightarrow\quad
 |(\theta_k,\theta_l)|\geq 2^{-s-1}.
\end{equation}

\begin{corollary}\label{cor:codedarc}
For any distinct \(k,l\geq0\),
\[
\Theta_\alpha^{-1}((\theta_k,\theta_l))
=[x_k,x_l).
\]
Moreover, writing \(m=\min\{k,l\}\), we have
\[
|(\theta_k,\theta_l)|\leq 2^{-m}
\]
if and only if
\[
(x_k,x_l)\cap\{x_s:0\leq s<m\}=\varnothing.
\]
\end{corollary}
\begin{proof}
By Lemma~\ref{lem:binary}, $\theta_j$ lies strictly inside the jump
at $x_j$, giving the first assertion by strict monotonicity.
If there is no earlier mark, the three-term formula bounds the length by
$\sum_{s\geq m}2^{-s-1}=2^{-m}$.  On the other hand, any earlier mark contributes at least
$2^{-m}$ in addition to the two positive endpoint terms.
\end{proof}

\section{Landing at the Cremer point}\label{sec:landing}

We first prove that ${Y_\alpha}$ has full measure.
The construction in the proof of Theorem~\ref{thm:A} will then
give $2^{\aleph_0}$ exceptional phases.

\subsection{Almost-everywhere landing}
We write $\alpha=[0;a_1,a_2,\ldots]$ and, at level
$m\geq1$, set $q=q_m(\alpha)$ and $Q=q_{m+1}(\alpha)$.
Since $P_\alpha$ is Cremer, $\alpha$ is of unbounded
type by the Douady--Ghys theorem (Section~\ref{sec:welding}).
Along a subsequence with $a_{m+1}\to\infty$, we thus have
\[
  \frac{q}{Q}\leq\frac{1}{a_{m+1}}\rightarrow0.
\]
Since each level-$m$ tile has length at most $2/Q$ by \eqref{eq:cf},
the $3q$ tiles omitted by the pairing below have total length
tending to zero.

For $Q>3q$, we set
\[
  \mathcal I_m=\{k\in\ints:2q\leq k<Q-q\}.
\]
For \(k\in\mathcal I_m\), we set \(l=k+q\). When \(p_m>q\alpha\),
we pair the phase arc \((x_k,x_l)\) with the external arc
\((\theta_k,\theta_l)\). When \(p_m<q\alpha\), we reverse the endpoints
of these paired arcs only, including in unions over levels.
\begin{lemma}\label{lem:pairs}
The arcs $(x_k,x_l)$ are the interiors of all but $3q$ tiles of
$\partn_m$ for $\alpha$.  For every such pair, we have
\[
 |(\theta_k,\theta_l)|\leq 2^{-k}\quad\text{and}\quad
 \Theta_\alpha((x_k,x_l))\subset(\theta_k,\theta_l)\pmod 1 .
\]
\end{lemma}
\begin{proof}
Since \(x_l-x_k\equiv p_m-q\alpha\pmod 1\), the phase arc has length
\(\ell_m(\alpha)\). By the best-approximation property in
Section~\ref{sec:tiles}, this is the minimum spacing in \(V_m\).
Both endpoints lie in \(V_m\), so \((x_k,x_l)\) is the interior of a tile.
The \(Q-3q\) tiles are distinct because their initial endpoints are
distinct. Since \((x_k,x_l)\) contains no \(x_s\) with \(s<k\),
Corollary~\ref{cor:codedarc} gives both assertions.
\end{proof}

For every \(k\in\mathcal I_m\) and \(l=k+q\), set
\[
\widehat{L}_l^+:=L_l^+\cup R_P\bigl(\theta_l,[2^{-l},2^{-k}]\bigr).
\]
It is a full continuum connecting \(H\) to the equipotential curve of potential $2^{-k}$, just as \(L_k^+\) is, and it is disjoint from \(L_k^+\). Set
\[
       s_k=\operatorname{length}R_P\bigl(\theta_l,[2^{-l},2^{-k}]\bigr)
       \quad\text{and}\quad
       \Delta_k=d_k+d_l+D_k+D_l+s_k.
\]

For a given $\varepsilon>0$, we call the index $k$, or the pair $(x_k,x_l)$, \emph{good} if
$\Delta_k<\varepsilon/10$.  This condition is purely geometric.

\begin{proposition}\label{prop:total}
Fix $\varepsilon>0$.  Let $m\to\infty$ along any sequence of levels
such that $q_m(\alpha)/q_{m+1}(\alpha)\to0$.  Then
\[
 m_{\tor}\Biggl(
   \bigcup_{\substack{k\in\mathcal I_m\\ \Delta_k<\varepsilon/10}}
     (x_k,x_{k+q})\Biggr)\longrightarrow 1 .
\]
\end{proposition}
\begin{proof}
We first estimate the lengths $s_k$ of the added ray segments.
At every level with $Q>3q$ we have
\begin{equation}\label{eq:sharp}
 \sum_{k\in\mathcal I_m}s_k^2
 \leq Cq\,\mathscr A(2^{-2q})=o(q).
\end{equation}
We check the hypotheses of Lemma~\ref{lem:cost} for $f=P$, $t=2^{-2q}$ and
\[
 \xi_k=\theta_{k+q},\quad a_k=2^{-(k+q)},\quad b_k=2^{-k}\leq t.
\]
If $k<h$ are both active at $u$, then $2^{-(k+q)}<u\leq2^{-h}$.
Thus $k<h<k+q<h+q$, so the four marks are distinct.

By Lemma~\ref{lem:pairs}, the two paired phase arcs are disjoint.
Since both pairs have the same orientation, the circular order is,
up to reversal,
\[
       x_k,\quad x_{k+q},\quad x_h,\quad x_{h+q}.
\]
Arcs between marks from different pairs are positively oriented,
as in Section~\ref{sec:order}. For the order shown, we deduce from
\eqref{eq:arc} that
\[
\begin{aligned}
 x_h\in(x_{k+q},x_{h+q}) &\quad\Longrightarrow\quad
     |(\xi_k,\xi_h)|\geq 2^{-h-1},\\
 x_k\in(x_{h+q},x_{k+q}) &\quad\Longrightarrow\quad
     |(\xi_h,\xi_k)|\geq 2^{-k-1}.
\end{aligned}
\]
For the reverse order the two bounds are interchanged. In either case,
\[
 \|\xi_k-\xi_h\|_{\tor}
 =\min\bigl\{|(\xi_k,\xi_h)|,|(\xi_h,\xi_k)|\bigr\}
 \geq 2^{-h-1}\geq u/2.
\]
Since $\log(b_k/a_k)=q\log 2$, \eqref{eq:sharp} now follows from \eqref{eq:cost}.

As $k$ ranges over $\mathcal I_m$, the indices $k$ and $k+q$
lie in $[q,Q)$, and each index occurs at most twice.
We bound the sum of the $s_k$ by Cauchy--Schwarz. Thus
\[
 \frac1Q\sum_{k\in\mathcal I_m}\Delta_k
 \leq\frac2Q\sum_{j<Q}d_j+\frac2Q\sum_{q\leq j<Q}D_j
       +\left(\frac1Q\sum_{k\in\mathcal I_m}s_k^2\right)^{1/2}
 \longrightarrow0
\]
by Propositions~\ref{prop:mean} and~\ref{prop:outer} together with
\eqref{eq:sharp}.
Since $\Delta_k\geq\varepsilon/10$ for each bad index,
there are only $o(Q)$ such indices.

By Lemma~\ref{lem:pairs}, the paired arcs cover the interiors of
all but $3q$ tiles. We lose only $o(Q)$ additional tiles when we
discard the bad pairs. As each tile has length at most
$\ell_m+\ell_{m+1}<2/Q$ by \eqref{eq:cf}, the uncovered set has
measure at most $6q/Q+o(1)$.  This tends to zero whenever $q/Q\to0$.
\end{proof}

\begin{proposition}\label{prop:trap}
For every $\varepsilon>0$ there is an open set
$U_\varepsilon\subset\tor$ of full Lebesgue measure such that for
each $x\in U_\varepsilon$ there are an open arc $I_x$ containing
$\Theta_\alpha(x)$ and a number $t_x>0$ such that
\[
        |R_P(\theta,u)|<\varepsilon,\quad\forall\ 0<u<t_x,\ \theta\in I_x.
\]
{In particular, ${Y_\alpha}$ has full measure.}
\end{proposition}
\begin{proof}
For a good index $k$, we set $l=k+q$ and $t=2^{-k}$.
With $E_k$ and $E_l$ as in Section~\ref{sec:limit}, we define
\[
 C=E_k\cup E_l\cup L_k^+\cup \wh{L}_l^+.
\]
Then $C$ is a continuum through $0$ with
${\diam C\leq\Delta_k<\varepsilon/10}$.

{By construction, $C$ lies in}
$\overline{\Omega_P(t)}$ and meets $\partial\Omega_P(t)$ only at
$a_t=R_P(\theta_k,t)$ and $b_t=R_P(\theta_l,t)$.  We set
\[
 \Gamma_t=\{R_P(\theta,t):\theta\in{\overline{(\theta_k,\theta_l)}}\}
             \subset\partial\Omega_P(t).
\]
Since $|(\theta_k,\theta_l)|\leq t=2^{-k}$ and
$\mathscr A(t)\leq\mathscr A(2^{-2q})\to0$, estimate \eqref{eq:equip} implies
$\diam\Gamma_t<\varepsilon/2$ for all $m\geq m_0(\varepsilon)$,
uniformly in $k$.  Hence $C\cup\Gamma_t\subset D(0,\varepsilon)$.

We claim that $R_P(\theta,u)\in D(0,\varepsilon)$ whenever
$\theta\in(\theta_k,\theta_l)$ and $0<u<t$.

Let $W$ be the component of $\sph\setminus C$ containing $\infty$.
Then  $W$ is simply connected, and 
for every  $\theta\in(\theta_k,\theta_l)$, the ray $R_P(\theta)$ avoids $C$. Thus $R_P(\theta)\subset W$ and
$\Gamma_t\setminus\{a_t,b_t\}\subset W$.
As $a_t,b_t\in C$, the arc $\Gamma_t$ is a crosscut of $W$.

By the Crosscut Theorem \cite[\S 2]{Rem}, $W\setminus\Gamma_t$ has
two components $W_1,W_2$, with $\infty\in W_2$.
The connected set $\sph\setminus D(0,\varepsilon)$ contains $\infty$
{and is disjoint} from $C\cup\Gamma_t$, so it lies in $W_2$.
Hence $W_1\subset D(0,\varepsilon)$.
The ray $R_P(\theta)$ crosses $\Gamma_t$ transversely
exactly once, at $R_P(\theta,t)$.  As the potential decreases
through $t$, the ray passes from $W_2$ into $W_1$ and cannot leave
it (Figure~\ref{fig:cross}).  This proves the claim.
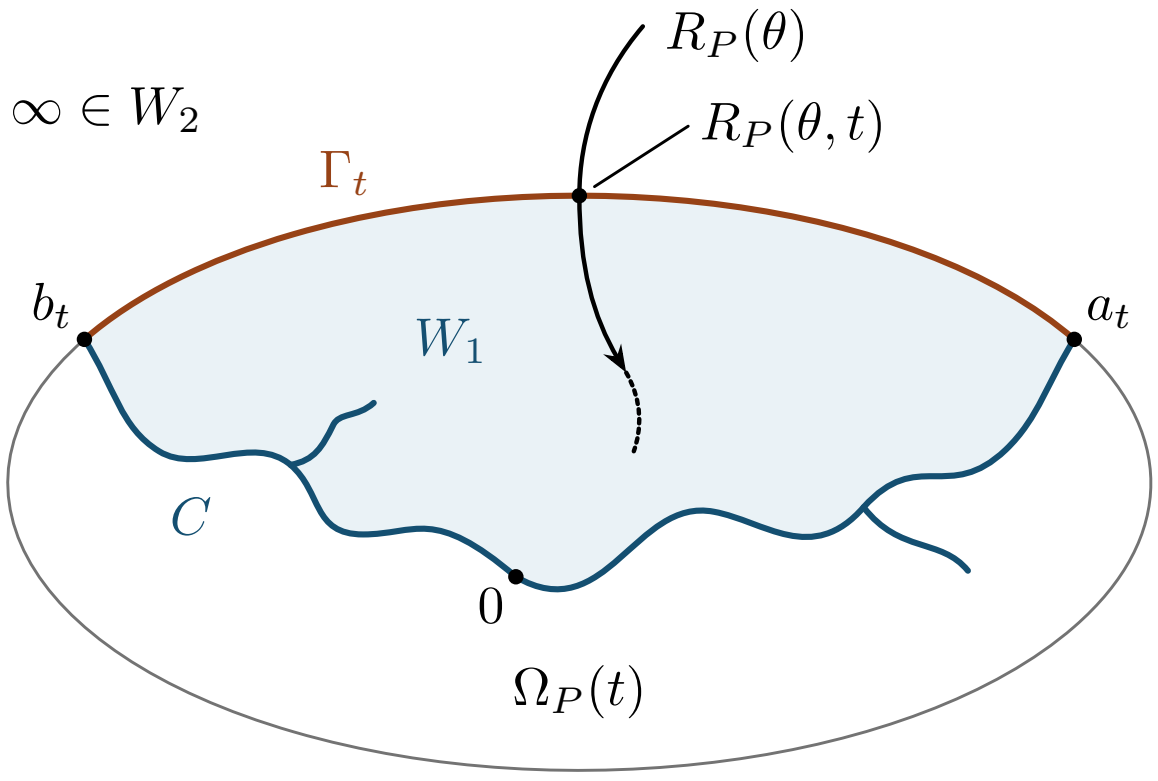
\begin{figure}[htbp]
\centering
\begin{tikzpicture}[raypic]
 \coordinate (Z) at (0,-.50);
 \coordinate (A) at ($(Z)+(30:3.78 and 1.90)$);
 \coordinate (B) at ($(Z)+(150:3.78 and 1.90)$);
 \coordinate (O) at (-.42,-1.12);
 \coordinate (T) at (0,1.40);
 \def\cutpath{(A) arc[start angle=30,end angle=150,x radius=3.78,y radius=1.90]}
 \draw[fine,black!55] (B) arc[start angle=150,end angle=390,x radius=3.78,y radius=1.90];
 \def\chainpath{.. controls (-3.07,.13) and (-3.04,-.13) .. (-2.78,-.29)
   .. controls (-2.52,-.45) and (-2.16,-.17) .. (-1.91,-.38)
   .. controls (-1.70,-.56) and (-1.77,-.84) .. (-1.43,-.84)
   .. controls (-1.08,-.84) and (-.97,-.65) .. (O)
   .. controls (.18,-1.47) and (.37,-.59) .. (.89,-.69)
   .. controls (1.22,-.75) and (1.54,-1.05) .. (1.88,-.66)
   .. controls (2.24,-.26) and (2.44,-.64) .. (2.82,-.28)
   .. controls (3.04,-.07) and (3.10,.18) .. (A)}
 \fill[raylight] \cutpath \chainpath -- cycle;
 \draw[darkline] (B) \chainpath;
 \draw[darkline] (-1.91,-.38) .. controls (-1.75,-.35) and (-1.70,-.26)
   .. (-1.63,-.12) .. controls (-1.59,-.03) and (-1.47,-.07) .. (-1.36,.03);
 \draw[darkline] (1.88,-.66) .. controls (2.12,-.97) and (2.39,-.86)
   .. (2.57,-1.08);
 \draw[warmline] \cutpath;
 \draw[black,line width=.83pt,raytip] (.42,2.52)
       .. controls (.13,2.18) and (0,1.79) .. (T)
       .. controls (0,.93) and (.09,.60) .. (.31,.23);
 \draw[black,line width=.83pt,densely dotted] (.31,.23)
       .. controls (.42,.04) and (.41,-.15) .. (.36,-.29);
 \foreach \p in {A,B,T,O}{\fill (\p) circle (1.45pt);}
 \node[above right,inner sep=2pt] at (A) {$a_t$};
 \node[above left,inner sep=2pt] at (B) {$b_t$};
 \node[below left,inner sep=2pt] at (O) {$0$};
 \node[rayink] at (-2.57,-.72) {$C$};
 \node[raywarm] at (-1.55,1.55) {$\Gamma_t$};
 \node[rayink] at (-.85,.44) {$W_1$};
 \node at (-3.13,1.97) {$\infty\in W_2$};
 \node at (0,-1.88) {$\Omega_P(t)$};
 \node[right] at (.43,2.46) {$R_P(\theta)$};
 \draw[fine] (.10,1.46)--(.72,1.86);
 \node[right,inner sep=2pt] at (.72,1.86) {$R_P(\theta,t)$};
\end{tikzpicture}
\caption{The arc $\Gamma_t\subset\partial\Omega_P(t)$ meets the
 continuum $C$ at $a_t$ and $b_t$.  The ray enters the shaded component $W_1$ at $R_P(\theta,t)$.}\label{fig:cross}
\end{figure}

For $x\in(x_k,x_l)$, Lemma~\ref{lem:pairs} allows us to take
$I_x=(\theta_k,\theta_l)$ and $t_x=2^{-k}$. We therefore set
\[
      U_\varepsilon=
          \bigcup_{\substack{m\geq m_0(\varepsilon)\\ Q>3q}}
          \ \bigcup_{\substack{k\in\mathcal I_m\\
                                \Delta_k<\varepsilon/10}}(x_k,x_{k+q}).
\]
Along any sequence with $q/Q\to0$, all good phase arcs eventually
lie in $U_\varepsilon$. Hence $m_{\tor}(U_\varepsilon)=1$ by
Proposition~\ref{prop:total}.
For any $x$ in the full-measure set $\bigcap_{n\geq1}U_{1/n}$,
the definition of the impression implies
$\Imp(\Theta_\alpha(x))\subset\bigcap_{n\geq1}\overline D(0,1/n)=\{0\}$.
This implies  $m_{\mathbb T}(Y_\alpha)=1$.
\end{proof}

\subsection{Proofs of the main results}\label{sec:branching}
If the rays at distinct angles $\nu,\eta$ land at $0$, the Jordan curve
$\mathcal R(\nu,\eta)=R_P(\nu)\cup R_P(\eta)\cup\{0,\infty\}$
bounds two domains $U(\nu,\eta)$ and $U(\eta,\nu)$.
We label them so that $R_P(\theta)\subset U(\nu,\eta)$ for $\theta\in(\nu,\eta)$.
It then follows that $\Imp(\theta)\subset\overline{U(\nu,\eta)}$.

\begin{lemma}\label{lem:separation}
Let $w_n=P^n(c)$ for $n\geq0$.  Suppose that
\[
 (m_j\alpha,w_{m_j})\longrightarrow(x,z)\quad\text{and}\quad
 (n_j\alpha,w_{n_j})\longrightarrow(y,z')
 \quad\text{in }\tor\times J(P) .
\]
If $x\ne y$ and $z,z'\ne0$, then $z$ and $z'$ belong to distinct
components of $J(P)\setminus\{0\}$.
\end{lemma}

\begin{proof}
To separate the critical orbit by landing rays, we first
relate it to the rotation orbit of phase $0$. We claim that
\[
 P^n(c)\in\Imp(\Theta_\alpha(n\alpha))
 \qquad(n\geq0).
\]
Since $P(R_P(\theta,t))=R_P(\tau\theta,2t)$, we have
$P(\Imp(\theta))\subset\Imp(\tau\theta)$. By the rotation identity
$\tau^n(\Theta_\alpha(0))=\Theta_\alpha(n\alpha)$ from
Section~\ref{sec:intro}, it suffices to show that
\[
 c\in\Imp(a)\quad\text{with}\quad a=\Theta_\alpha(0).
\]
This is a known property of the rotational Cantor set
(see \cite[Theorem~6.3]{GMO} and \cite[\S\,3]{BO}).
We give a direct proof.

We choose a sequence of points in the basin of infinity converging to $c$.
Their potentials tend to zero, and a subsequence of their angles
converges to some $u$, so $c\in\Imp(u)$.
The involution $\iota$ exchanges the two preimages of each finite
point in the basin. Hence
\(\iota(R_P(\theta,t))=R_P(\theta+1/2,t)\). Since \(\iota(c)=c\), we also have \(c\in\Imp(u+1/2)\).

{If two rays landing at $0$ had angles $\nu,\eta$ in different components of $\mathbb T\setminus\{u,u+1/2\}$, the impressions at $u,u+1/2$
would lie in the closures of different components of
$\sph\setminus {\mathcal R(\nu,\eta)}$. Their common point $c$ would then equal $0$, a contradiction.
Thus all angles of rays landing at $0$ lie in a closed semicircle $I$
with endpoints $u,u+1/2$.}
By Proposition~\ref{prop:trap}, \({Y_\alpha}\) is dense and \(\Theta_\alpha({Y_\alpha})\subset I\). We choose \(y_j,y_j'\in {Y_\alpha}\cap(0,1)\) with \(y_j\to0^+\) and \(y_j'\to1^-\). Then
\[
 \Theta_\alpha(y_j)\to a=\Theta_\alpha(0),\quad
 \Theta_\alpha(y_j')\to b=\Theta_\alpha(1-).
\]
Thus \(a,b\in I\). Since \(b-a=1/2\) by \eqref{eq:step}, 
\(\{a,b\}=\{u,u+1/2\}\), proving the claim.

We now choose \(p\in {Y_\alpha}\cap(x,y)\) and \(q\in {Y_\alpha}\cap(y,x)\). Then \(x\in(q,p)\) and \(y\in(p,q)\). For all sufficiently large \(j\), we have
\(m_j\alpha\in(q,p)\) and \(n_j\alpha\in(p,q)\).
The rays at $\nu=\Theta_\alpha(p)$ and $\eta=\Theta_\alpha(q)$
land at $0$. Since $\Theta_\alpha$ preserves circular order,
\[
 \Theta_\alpha(m_j\alpha)\in (\eta,\nu),\qquad
 \Theta_\alpha(n_j\alpha)\in (\nu,\eta).
\]
By the claim, $w_{m_j}\in\overline{U(\eta,\nu)}$ and
$w_{n_j}\in\overline{U(\nu,\eta)}$. Their limits avoid $\mathcal R(\nu,\eta)$
since $z,z'\ne0$. Hence $z$ and $z'$ lie in distinct components of
$J(P)\setminus\{0\}$.
\end{proof}

\begin{proof}[Proof of Theorem~\ref{thm:A}]
Since ${Y_\alpha}$ has full measure by {Proposition~\ref{prop:trap}},
{it contains a compact set of positive measure and thus has
cardinality $2^{\aleph_0}$.} The injectivity of $\Theta_\alpha$
then gives $2^{\aleph_0}$ external rays landing at $0$.

By Ma\~n\'e's theorem~\cite{Ma}, the critical point $c$ is recurrent,
so we can choose $n_j\to\infty$ with $w_{n_j}\to c$.
We claim that $n_j\alpha\to0$ in $\tor$.
{Otherwise a subsequential limit $x\ne0$ would give the pairs
$(x,c)$ and $(0,c)$, the latter from the constant sequence $m_j=0$.
Lemma~\ref{lem:separation} would place $c$ in two distinct components, impossible.}
Consequently, for each fixed $n\geq0$,
\[
 (n+n_j)\alpha\rightarrow n\alpha\quad\text{and}\quad
 w_{n+n_j}=P^n(w_{n_j})\rightarrow w_n .
\]

Given $0<r<1/2$, we choose $r<s<1/2$ and set
\[
 F_s=\overline{\{n\alpha:n\geq0,\ |w_n|>s\}}\subset\tor .
\]
This set contains $0$ since $|c|=1/2$.  If $|w_n|>s$, then
$|w_{n+n_j}|>s$ for all large $j$.  Thus $n\alpha$ is a limit of
other phases in the defining set, since $\alpha$ is irrational.
Its closure $F_s$ is therefore perfect and has cardinality
$2^{\aleph_0}$.

For each $x\in F_s$, compactness gives a sequence with
$k_j\alpha\to x$ and $w_{k_j}\to z_x$, where $|z_x|\geq s$.
By Lemma~\ref{lem:separation} these points lie in pairwise distinct
components of $J(P)\setminus\{0\}$.  By the Boundary Bumping Theorem
\cite[Theorem~2.5]{BOT}, the closure of each component contains $0$.
Thus each of the components found above has diameter at least $s>r$.
The opposite cardinal bound follows from $J(P)\subset\pl$.
\end{proof}

\begin{proof}[Proof of Theorem~\ref{thm:B}]
The first assertion follows directly from Proposition~\ref{prop:trap}.
Let $F_s$ be the perfect set constructed in the proof of
Theorem~\ref{thm:A}.  At every continuity point $x\in F_s$ of
$\Theta_\alpha$, we take $k_j$ as above, so that $k_j\alpha\to x$
and $w_{k_j}\to z_x$.  By the proof of Lemma~\ref{lem:separation}
and continuity at $x$,
\[
 w_{k_j}\in\Imp(\Theta_\alpha(k_j\alpha))\quad\text{and}\quad
 \Theta_\alpha(k_j\alpha)\rightarrow\Theta_\alpha(x).
\]
By the closed-graph property of impressions established in
Section~\ref{sec:rays}, we have $z_x\in\Imp(\Theta_\alpha(x))$.
Since $|z_x|\geq s>0$, we have $x\notin {Y_\alpha}$.
The monotone lift of $\Theta_\alpha$ has at most countably
many discontinuities.  Thus $\tor\setminus {Y_\alpha}$ contains all
but countably many points of $F_s$ and has cardinality $2^{\aleph_0}$.
\end{proof}

\begin{proof}[Proof of Corollary~\ref{cor:bi}]
By \cite[Theorem~3]{SZ}, every biaccessible point lies in \(\cup_{n\ge0}P_\alpha^{-n}(0)\).

Conversely, let \(x\in P_\alpha^{-n}(0)\).
Since the critical point \(c\) is recurrent, its orbit never hits \(0\). Thus \(P_\alpha^n\) is locally univalent
at \(x\). We pull back two distinct rays from Theorem~\ref{thm:A}
along the inverse branch taking \(0\) to \(x\). This gives two
distinct rays landing at \(x\).
\end{proof}

\appendix
\section{Auxiliary conformal estimates}\label{sec:conformal}

\begin{lemma}[Negative Schwarzian in angular coordinates]\label{lem:angularSchwarzian}
Let $\Omega$ be a domain properly contained in
$\Disk^*=\pl\setminus\overline\Disk$ and let $g:\Omega\to\Disk^*$
be a holomorphic covering.  Suppose that $V\cap\Disk^*\subset\Omega$
for some neighborhood $V$ of an open arc $J\subset\partial\Disk$,
and that $g$ extends conformally across $J$ with $g(J)\subset\partial\Disk$.
Then $g|_J$ has negative Schwarzian derivative in the angular coordinate.
\end{lemma}

\begin{proof}
We consider the universal covering $\pi_*:\uphalf\to\Disk^*$,
$\pi_*(z)=e^{-2\pi iz}$.  For $x\in\Real$ with $\pi_*(x)\in J$,
let $\wt{g}$ be a local lift of $g$ near $x$, so that
\[
 \pi_*\circ\wt{g}=g\circ\pi_*.
\]
Since reversing the angular coordinate preserves the sign of the
Schwarzian, it suffices to prove $S\wt{g}(x)<0$.

We set $y=\wt{g}(x)$ and let $\Phi$ be the local inverse of
$\wt{g}$ with $\Phi(y)=x$.
Near $y$, $\Phi$ maps the upper half-plane locally into itself
and satisfies $g\circ\pi_*\circ\Phi=\pi_*$.

We now extend $\Phi$ in two steps (Figure~\ref{fig:lifts}).
First, $\Lambda=\pi_*\circ\Phi$ is a local lift of $\pi_*$
through $g$ on a small upper half-disk at $y$.  Since $\uphalf$ is
simply connected, the lifting theorem for covering maps gives a
unique extension of this lift to a holomorphic map
$\Lambda:\uphalf\to\Omega$ with $g\circ\Lambda=\pi_*$.
Next, since $\Omega\subset\Disk^*$, we lift $\Lambda$ through
$\pi_*$. We choose the lift that agrees with $\Phi$ just above $y$.
This gives the desired extension $\Phi:\uphalf\to\uphalf$ with
$\pi_*\circ\Phi=\Lambda$.

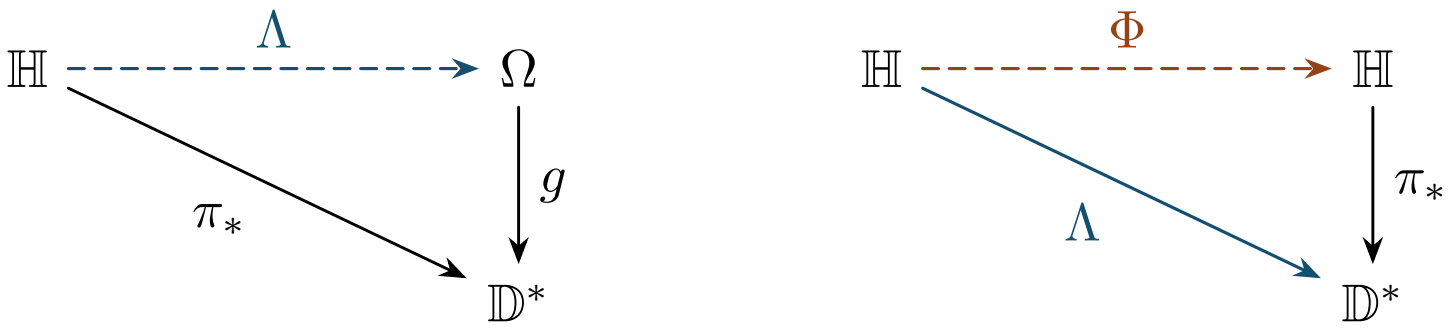
\begin{figure}[htbp]
\centering
\begin{tikzpicture}[raypic,x=1cm,y=1cm]
  \node (a) at (0,0) {$\uphalf$};
  \node (b) at (3.25,0) {$\Omega$};
  \node (c) at (3.25,-1.55) {$\Disk^*$};
  \draw[raytip,rayink,semithick,densely dashed]
    (a)--node[above]{$\Lambda$}(b);
  \draw[raytip,fine] (a)--node[below left]{$\pi_*$}(c);
  \draw[raytip,fine] (b)--node[right]{$g$}(c);
  \node (d) at (5.65,0) {$\uphalf$};
  \node (e) at (8.90,0) {$\uphalf$};
  \node (f) at (8.90,-1.55) {$\Disk^*$};
  \draw[raytip,raywarm,semithick,densely dashed]
    (d)--node[above]{$\Phi$}(e);
  \draw[raytip,rayink,semithick] (d)--node[below left]{$\Lambda$}(f);
  \draw[raytip,fine] (e)--node[right]{$\pi_*$}(f);
\end{tikzpicture}
\caption{The dashed arrows give the two successive lifts.}
\label{fig:lifts}
\end{figure}

Since \(\pi_*(\Phi(\uphalf))\subset\Omega\subsetneq\Disk^*\), \(\Phi\) fails to be an automorphism of \(\uphalf\). By construction, \(\Phi\) extends analytically across \(y\) and is real-valued on the real axis near \(y\). Hence
$F(z)=\Phi(y+z)-x$ maps $\uphalf$ into itself, satisfies $F(0)=0$
and has real Taylor coefficients at $0$, with $F'(0)>0$ by local
univalence and preservation of the upper half-plane. By Dubinin's boundary
inequality \cite[Theorem~1, (6), p.~650]{Dub},
$S\Phi(y)=SF(0)\geq0$.  Equality would make $F$, and hence $\Phi$,
a M\"obius automorphism of $\uphalf$.  Thus $S\Phi(y)>0$.
By the Schwarzian chain rule applied to $\wt{g}\circ\Phi=\id$
near $y$, we obtain
\[
 S\wt{g}(x)=-S\Phi(y)/\Phi'(y)^2<0.\qedhere
\]
\end{proof}

\begin{lemma}[A boundary distance estimate]\label{lem:boundaryDistance}
Let $\Delta\Subset\Disk$ be an open Jordan disk containing $0$.
Let $\Psi:\Disk\setminus\overline\Delta\to A$ be a conformal map onto a Jordan
annulus extending homeomorphically to the closures, with
$\Psi(\partial\Delta)=\partial\Disk$.  For a closed arc
$E\subset\partial\Disk$, denote $E'=\Psi(E)$.  If
$\diam E'\leq M\dist(E',\partial\Disk)$, then
\[
 \diam E\leq C(M)\dist(E,\Delta).
\]
\end{lemma}

\begin{proof}
We choose $p\in E$ with $d:=\dist(p,\Delta)=\dist(E,\Delta)$ and set
$r_0=\tfrac12\diam E$ and $a=\dist(E',\partial\Disk)$.

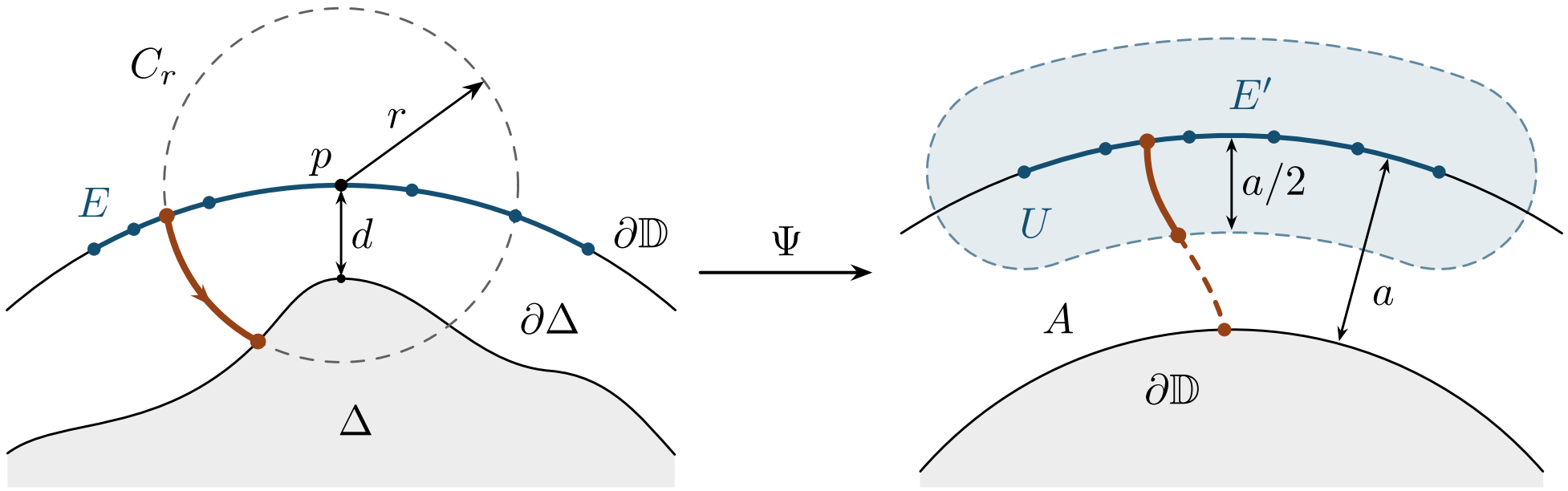
\begin{figure}[htbp]
\centering
\begin{tikzpicture}[raypic,x=1cm,y=1cm,
  measure/.style={fine,{Stealth[length=1.2mm]}-{Stealth[length=1.2mm]}}]
 \begin{scope}
  \pgfmathsetmacro{\crad}{8.4*sin(10)}
  \coordinate (hit) at (242:\crad);
  \def\innerarc{(-2.75,-2.21)
      .. controls (-2.32,-1.89) and (-1.48,-2.10) .. (hit)
      .. controls (-.45,-1.05) and (-.32,-.77) .. (0,-.77)
      .. controls (.68,-.77) and (1.02,-1.47) .. (1.72,-1.53)
      .. controls (2.21,-1.57) and (2.47,-1.91) .. (2.75,-2.22)}
  \fill[black!7] \innerarc -- (2.75,-2.49) -- (-2.75,-2.49) -- cycle;
  \draw[fine] \innerarc;
  \draw[fine,dashed,black!62] (0,0) circle (\crad);
  \begin{scope}[shift={(0,-4.2)}]
   \draw[fine] (131:4.2) arc (131:49:4.2);
   \draw[darkline] (119:4.2) arc (119:61:4.2);
   \foreach \b in {119,114,105,82,70,61}
     \fill[rayink] (\b:4.2) circle (1.55pt);
  \end{scope}
  \draw[warmline,line width=1.55pt] (190:\crad) arc (190:242:\crad);
  \draw[warmline,raytip] (202:\crad) arc (202:223:\crad);
  \fill[raywarm] (190:\crad) circle (1.85pt) (hit) circle (1.85pt);
  \draw[fine,raytip] (0,0) -- (36:\crad) node[midway,above left,inner sep=1pt] {$r$};
  \draw[measure] (0,-.04) -- (0,-.75) node[midway,right,inner sep=2pt] {$d$};
  \fill (0,0) circle (1.5pt) (0,-.77) circle (1.05pt);
  \node[above left,inner sep=2pt] at (0,0) {$p$};
  \node[rayink] at (-2.04,-.14) {$E$};
  \node at (2.47,-.39) {$\partial\Disk$};
  \node at (-1.54,.98) {$C_r$};
  \node at (.12,-1.94) {$\Delta$};
  \node at (1.72,-1.10) {$\partial\Delta$};
 \end{scope}
 \draw[raytip,line width=.75pt] (2.96,-.72) -- (4.38,-.72)
     node[midway,above] {$\Psi$};
 \begin{scope}[shift={(7.34,-4.59)}]
  \fill[black!7] (139:3.4) arc (139:41:3.4)
     -- (2.57,2.10) -- (-2.57,2.10) -- cycle;
  \draw[fine] (139:3.4) arc (139:41:3.4);
  \path[fill=rayink!11,draw=rayink!67,fine,densely dashed]
     (110:5.8) arc (110:70:5.8) arc (70:-110:.8)
     arc (70:110:4.2) arc (-70:-250:.8) -- cycle;
  \draw[fine] (123:5) arc (123:57:5);
  \draw[darkline] (110:5) arc (110:70:5);
  \foreach \b in {110,102,94,86,78,70}
    \fill[rayink] (\b:5) circle (1.55pt);
  \draw[warmline,line width=1.55pt] (98:5)
     .. controls +(-.01,-.36) and +(-.14,.23) .. (96:4.2);
  \draw[warmline,dashed] (96:4.2)
     .. controls +(.14,-.23) and +(-.06,.28) .. (91:3.4);
  \fill[raywarm] (98:5) circle (1.85pt) (96:4.2) circle (1.85pt)
                 (91:3.4) circle (1.6pt);
  \draw[measure] (90:4.98) -- (90:4.22) node[midway,right,inner sep=2pt] {$a/2$};
  \draw[measure] (75:4.98) -- (75:3.42);
  \node at (1.25,3.68) {$a$};
  \node[rayink] at (.16,5.35) {$E'$};
  \node[rayink] at (-1.61,4.28) {$U$};
  \node at (-1.43,3.49) {$A$};
  \node at (-.49,2.91) {$\partial\Disk$};
 \end{scope}
\end{tikzpicture}
\caption{For $d<r<r_0$, we follow $C_r$ from $E$ to its first contact
with $\partial\Delta$.  The image travels at least $a/2$ before leaving $U$.}\label{fig:buffer}
\end{figure}

Suppose \(d<r_0\). For \(d<r<r_0\le 1\), the circle \(C_r=\partial D(p,r)\)
meets both \(E\) and \(\Delta\) by connectedness. Indeed, \(p\in E\)
and \(\max_{z\in E}|z-p|\ge r_0\), while
\(\dist(p,\Delta)<r<|p|\) and \(0\in\Delta\).
We follow the arc \(C_r\cap\Disk\) from an endpoint in \(E\) to its first
contact with \(\partial\Delta\) (see Figure~\ref{fig:buffer}).
Its image joins \(E'\) to \(\partial\Disk\), and therefore travels at
least \(a/2\) before leaving the \(a/2\)-neighborhood \(U\) of \(E'\).
Cauchy--Schwarz on \(C_r\) now gives
\[
a^2\le 8\pi r\int_{C_r\cap\Psi^{-1}(U)}|\Psi'|^2\,|dz|.
\]
We integrate with respect to \(\dm r/r\) from \(d\) to \(r_0\)
and use the univalence of \(\Psi\) to obtain
\[
 \frac{a^2}{8\pi}\log\frac{r_0}{d}
 \le \iint_{\Psi^{-1}(U)}|\Psi'|^2\dm A
 \le \area U\le \pi(M+1/2)^2a^2.
\]
Indeed, $U$ lies in the disk of radius $(M+1/2)a$ about any point
of $E'$.  Thus $r_0/d$ is bounded in terms of $M$ alone.
\end{proof}

\section{Quasisymmetric gluing on the boundary of a square}\label{sec:squaregluing}

Let $S=\partial[0,1]^2$ be equipped with the Euclidean metric,
and denote by $|I|$ the arclength of an arc $I\subset S$.
We bisect both vertical sides of $S$. The resulting six pieces are
the two horizontal sides and the four vertical half-sides.

\begin{lemma}\label{lem:squaregluing}
Let $H:S\to S$ be a homeomorphism mapping each piece onto a piece.
Suppose that for some $M\geq 1$,
\[
    M^{-1}\leq\frac{|H(I)|}{|H(I')|}\leq M
\]
whenever $I,I'$ are adjacent segments of equal length
\begin{enumerate}
\item[\rm(i)] contained in a single piece, or
\item[\rm(ii)] emanating from a common endpoint of two adjacent
pieces, one in each.
\end{enumerate}
Then $H$ is quasisymmetric with distortion function depending
only on $M$.
\end{lemma}

\begin{proof}
For each $n\geq1$, divide each side of $S$ into $2^n$ equal intervals.
All endpoints of the six pieces are subdivision points, so any two
adjacent intervals at the same level satisfy \textup{(i)} or \textup{(ii)}.

Let $d$ be the shorter arclength metric on $S$.  Fix distinct
$x,y,z\in S$ with $d(x,y)\leq d(x,z)=t\leq2$.  Let $I,I'$ be the
two arcs of length $t$ starting at $x$ in opposite directions.

We choose a subdivision of mesh $\delta=2^{-n}$ with $2\delta\leq t\leq4\delta$.
The intervals overlapping $I\cup I'$ are consecutive
in cyclic order.  There are at most nine since $2t\leq8\delta$.
For $t=2$ these are all eight intervals of level one.
Each of $I,I'$ contains a full interval since $t\geq2\delta$.

Let $\lambda$ be the smallest image length among these intervals.
By at most eight successive comparisons, each has image
length at most $M^8\lambda$.  Since $y\in I\cup I'$, the images of
these intervals cover an arc joining $H(x)$ to $H(y)$.  The two arcs
from $x$ to $z$ have lengths $t$ and $4-t\geq t$, so each contains
one of $I,I'$.  Hence both arcs from $H(x)$ to $H(z)$ have length
at least $\lambda$, and
\[
 d(H(x),H(y))\leq9M^8\lambda\leq9M^8d(H(x),H(z)).
\]

Thus $H$ is weakly $9M^8$-quasisymmetric in $d$.  As $(S,d)$ is
isometric to a circle of circumference $4$ with its arclength metric,
it is connected and doubling with an absolute constant.  By Bonk
\cite[Proposition~3.2]{Bonk}, $H$ is $\eta_M$-quasisymmetric in $d$
with $\eta_M$ depending only on $M$.  Since
$|x-y|\leq d(x,y)\leq2|x-y|$, we may take $s\mapsto 2\eta_M(2s)$
as the distortion function in the Euclidean metric.
\end{proof}

\PaperNeedspace{12\baselineskip}

\par\medskip
\noindent\begin{minipage}{\linewidth}
	\normalfont\normalsize\raggedright
	
	Yan Gao\\
	School of Mathematical Sciences,\\
	Shenzhen University, Shenzhen, 518052, P. R. China.\\
	gyan@szu.edu.cn\\[0.5\baselineskip]
	Peng Huang\\
	Academy of Mathematics and Systems Science,\\
	Chinese Academy of Sciences, Beijing, 100190, P. R. China.\\
	huangpeng@amss.ac.cn\\[0.5\baselineskip]

	Wenjuan Peng\\
	State Key Laboratory of Mathematical Sciences,\\ Academy of Mathematics and Systems Science,\\
	Chinese Academy of Sciences, Beijing, 100190, P. R. China.\\
	wenjpeng@amss.ac.cn
	
\end{minipage}

\end{document}